\documentclass[final,3p,nopreprintline]{elsarticle}
\usepackage[T1]{fontenc}
\usepackage{lmodern}
\usepackage{amsmath,amsthm,amssymb,mathrsfs,mathtools}
\usepackage{latexsym}
\usepackage[pagewise]{lineno}
\usepackage{enumitem,needspace,etoolbox}
\usepackage{microtype}
\usepackage[hidelinks]{hyperref}
\usepackage{bookmark}
\newtheorem{thm}{Theorem}[section]
\newtheorem{pro}[thm]{Proposition}
\newtheorem{cor}[thm]{Corollary}
\newtheorem{lem}[thm]{Lemma}
\newtheoremstyle{remarkblock}
  {\topsep}{\topsep}
  {\normalfont}{}
  {\bfseries}{.}{.5em}{}
\theoremstyle{remarkblock}
\newtheorem{Remark}[thm]{Remark}
\newenvironment{Proof}[1][Proof]{\begin{proof}[\normalfont\bfseries #1]}{\end{proof}}

\numberwithin{equation}{section}
\numberwithin{figure}{section}
\allowdisplaybreaks[2]
\setlist[enumerate]{leftmargin=2em,itemsep=3pt,topsep=5pt}
\makeatletter
\newcommand{\statementspace}{\if@nobreak\else\Needspace{3\baselineskip}\fi}
\BeforeBeginEnvironment{thm}{\statementspace}
\BeforeBeginEnvironment{pro}{\statementspace}
\BeforeBeginEnvironment{lem}{\statementspace}
\BeforeBeginEnvironment{cor}{\statementspace}
\g@addto@macro\normalsize{%
  \abovedisplayskip=7.5pt plus 3pt minus 2pt
  \belowdisplayskip=7.5pt plus 3pt minus 2pt
  \abovedisplayshortskip=0pt plus 3pt
  \belowdisplayshortskip=6.5pt plus 3.5pt minus 3pt}
\makeatother

\newcommand{\R}{\mathbb R}
\newcommand{\X}{{X^1}}
\newcommand{\q}{\vec Q}
\newcommand{\kvec}{\q'}
\newcommand{\B}{\mathcal B}
\newcommand{\Hq}{q_L}
\newcommand{\T}{T}
\newcommand{\UU}{U}
\newcommand{\NN}{J\widetilde{\mathcal N}}
\newcommand{\ep}{\vec\varphi_+}
\newcommand{\evminus}{\vec\varphi_-}
\newcommand{\epm}{\vec\varphi_\pm}
\newcommand{\Sc}{\mathcal S_0}
\newcommand{\eps}{\varepsilon}
\newcommand{\norm}[1]{\left\Vert#1\right\Vert}
\newcommand{\pair}[2]{\left\langle #1,#2\right\rangle}
\newcommand{\dd}{\,\mathrm d}
\newcommand{\dist}{\operatorname{dist}}
\newcommand{\doi}[1]{\href{https://doi.org/#1}{\nolinkurl{doi:#1}}}
\DeclareMathOperator{\sgn}{sgn}
\hypersetup{pdftitle={Global dynamics near a standing wave for the generalized Boussinesq equation}}
\journal{Advances in Mathematics}
\biboptions{sort&compress}

\begin{document}
\begin{frontmatter}

\title{Global dynamics near a standing wave for the generalized Boussinesq equation}

\author[snnu]{Xiaoguang Li}
\ead{lixgmath@163.com}
\author[fudan]{Jun Wang\corref{cor1}}
\ead{wjmath2026@163.com}
\cortext[cor1]{Corresponding author.}

\affiliation[snnu]{organization={School of Mathematical Sciences, Sichuan Normal University},
                  city={Chengdu}, postcode={610068}, country={P.R. China}}
\affiliation[fudan]{organization={School of Mathematical Sciences, Fudan University},
                   city={Shanghai}, postcode={200433}, country={P.R. China}}

\begin{abstract}
We study the generalized good Boussinesq equation,
\[
u_{tt}-u_{xx}+u_{xxxx}+(|u|^{p}u)_{xx}=0,
\qquad (t,x)\in\mathbb R\times\mathbb R,
\]
which models weakly nonlinear long waves propagating in both directions. For $p>6$, we classify the global dynamics arising from initial states
$(u(0),\partial_x^{-1}u_t(0))$ in a sufficiently small $H^1\times L^2$
neighborhood of the standing-wave orbit. In each time direction, every
such solution either remains trapped near the orbit, scatters in the
energy space, or blows up in finite time. Considering forward and backward time together, all nine combinations occur for initial data in arbitrarily small neighborhoods of the orbit. Trapped solutions exist globally in the corresponding
direction and remain uniformly close to the orbit. In contrast, solutions that leave a fixed neighborhood of the orbit reach either a positive or a negative exit, with the sign determined by a variational functional. A key step here is to establish scattering after a positive exit. 
To this end, we develop a reference-trajectory comparison method. We construct a reference trajectory solution that converges to the standing wave in one time direction and scatters in the other. By applying suitable time and space shifts, we obtain a uniformly small comparison error between this trajectory and each positive-exit solution at a finite time. The smallness of this error allows us to transfer scattering to every solution with a positive exit. After a negative exit, a no-return argument followed by a regularized concavity estimate yields finite-time blow-up. Using time reversal, we can complete the global classification by extending the dynamical characterizations to the opposite direction.
\end{abstract}


\end{frontmatter}

\section{Introduction}\label{sec:main}
\subsection{Model and background}
The classical Boussinesq equation describes long surface waves in an
irrotational, inviscid fluid in a rectangular channel with a flat
bottom~\cite{Boussinesq1872}. In the shallow-water regime, the wave
amplitude is small and the wavelength is large compared with the
undisturbed depth. The model retains weak nonlinearity and dispersion while
allowing waves to travel in both spatial directions~\cite{Whitham1974}.

To avoid the short-wave linear instability of the classical scalar model,
the quadratic good Boussinesq equation uses the opposite sign for the
fourth-order spatial term. In normalized form, it reads
\[
 u_{tt}-u_{xx}+u_{xxxx}+(u^2)_{xx}=0.
\]
Its linear dispersion relation
is $\omega^2=\xi^2+\xi^4$, so the temporal frequencies are real at every
spatial frequency~\cite{CharlierLenellsWang2023}. Replacing the quadratic response by a focusing power nonlinearity leads to the
generalized good Boussinesq equation
\begin{equation}\label{eq:scalarGBQ}
 u_{tt}-u_{xx}+u_{xxxx}+(|u|^pu)_{xx}=0,
 \qquad (t,x)\in\R\times\R.
\end{equation}
This generalization provides a natural setting for studying the
competition between dispersion, solitary-wave motion, and nonlinear
concentration~\cite{BonaSachs1988,Maulen2023}.

Throughout, $f(s)=|s|^ps$, $s\in\R$, denotes the scalar nonlinearity.
We use the first-order Hamiltonian formulation
\begin{equation}\label{eq:pde}
 u_t=v_x,\qquad v_t=\partial_x\bigl(u-u_{xx}-|u|^pu\bigr),
\end{equation}
and work in the natural energy space
$X^1=H^1(\mathbb R)\times L^2(\mathbb R)$, equipped with
\begin{equation}\label{eq:Xnorm}
 \norm{(u,v)}_\X^2=\norm{u_x}_2^2+\norm u_2^2+\norm v_2^2.
\end{equation}
For \(\vec u=(u,v)^T\), the conserved energy and momentum are
\begin{align}
 E(u,v)&=\tfrac12\norm{(u,v)}_\X^2
                -\tfrac1{p+2}\norm u_{p+2}^{p+2},\label{eq:energy}\\
 I(u,v)&=\int_\R uv\dd x.\label{eq:momentum}
\end{align}
To separate the linear and nonlinear parts of the evolution, set
\[
\mathcal A=\operatorname{diag}(1-\partial_x^2,1),\qquad
J=
\begin{pmatrix}
0&\partial_x\\
\partial_x&0
\end{pmatrix},
\qquad
\mathcal N(\vec u)=(-|u|^pu,0)^T.
\]
Then the system takes the form
\[
\partial_t\vec u=J\mathcal A\vec u+J\mathcal N(\vec u).
\]
The free evolution \(U(t)=e^{tJ\mathcal A}\) is a strongly continuous unitary group on \(X^1\), preserving the quadratic part of \(E\).

The Cauchy problem for~\eqref{eq:pde} is locally well posed in
$\X$; see Liu~\cite[Lemma~3.2]{Liu1997}. In particular, every
$\vec u_0\in\X$ generates a unique maximal solution
$\vec u\in C((T_-,T_+);\X)$. The flow depends continuously on the
initial data on compact subintervals of $(T_-,T_+)$ and conserves
$E$ and $I$. Since $J\mathcal N:\X\to\X$ is Lipschitz on bounded
sets, the Duhamel formulation gives a uniform local existence time on bounded
subsets of $\X$. Consequently,
\[
 T_+<\infty
 \quad\Longrightarrow\quad
 \norm{\vec u(t)}_\X\longrightarrow\infty
 \qquad(t\uparrow T_+),
\]
with the analogous statement at a finite backward endpoint.

This paper is concerned with the standing wave $\q=(Q,0)^T$
of~\eqref{eq:pde}, where $Q$ is the positive even $H^1(\mathbb R)$ solution of
$-Q''+Q-Q^{p+1}=0$ and is given explicitly by
\[
 Q(x)=\left(\frac{p+2}{2}\right)^{1/p}
             \operatorname{sech}^{2/p}\!\left(\frac{px}{2}\right).
\]

The standing wave is the zero-speed member of the traveling-wave family
\begin{equation}\label{eq:introtravel}
 \vec Q_c(x-ct)=(Q_c(x-ct),-cQ_c(x-ct))^T,\qquad |c|<1,
\end{equation}
where
\[
 Q_c(x)=(1-c^2)^{1/p}Q\bigl(\sqrt{1-c^2}\,x\bigr),\qquad
 -Q_c''+(1-c^2)Q_c-Q_c^{p+1}=0.
\]
For $0<p<4$, Bona and Sachs~\cite{BonaSachs1988} established orbital
stability for $p/4<c^2<1$ using the Grillakis--Shatah--Strauss
criterion~\cite{GSS1987}. Liu~\cite{Liu1993} proved orbital
instability when $0<p<4$ and $c^2<p/4$, and for all $|c|<1$
when $p\ge4$. Moreover, strong instability by blow-up was studied
in~\cite{Liu1995,LiuOhtaTodorova2007}. In the degenerate case $0<p<4$ and
$c^2=p/4$, the standard GSS criterion is inconclusive.
Li, Ohta, Wu, and Xue~\cite{LiOhtaWuXue2020} proved orbital
instability in this case through modulation analysis and virial
arguments. 

Orbital instability means that some solutions starting arbitrarily
close to the standing-wave orbit can leave a fixed neighborhood.
In contrast, Maul\'en~\cite{Maulen2023} constructed a manifold of
even--odd initial data for which solutions remain close to the
standing wave in forward time. These results naturally raise two
related questions for general perturbations. One is to determine
which solutions remain close to the orbit, and the other is to
describe the long-time dynamics of those that leave its neighborhood.

Both questions attract attention in a wide range of dispersive models
admitting unstable solitary waves. The first question leads to local invariant-manifold theory, which describes
the stable, unstable, and center directions near a solitary wave. Two standard approaches are the
graph-transform framework of Bates and Jones~\cite{BJ1989} and the
Lyapunov--Perron method. For instance, Nakanishi and Schlag~\cite{NSmanifolds2012}
adapted the graph-transform method to the nonlinear Klein--Gordon
equation, while Jin, Lin, and Zeng~\cite{JLZ2019} used the
Lyapunov--Perron method for the supercritical generalized KdV equation.
Asymptotic stability gives further information
about solutions that remain near a solitary wave, as illustrated
by work on KdV and subcritical generalized KdV~\cite{PW94,MM01,MM05,MM08}.

The second question has been studied for several dispersive models,
including the nonlinear Schr\"odinger (NLS) equation, the nonlinear
Klein--Gordon (NLKG) equation, and the generalized KdV (gKdV) equation.
A global classification into trapping, scattering, and
finite-time blow-up was established by Nakanishi and Schlag for the
radial three-dimensional cubic nonlinear Schr\"odinger equation~\cite{NS2012}
and for the three-dimensional cubic Klein--Gordon equation with and
without radial symmetry~\cite{NSKG2011,NSKG2012}. Krieger, Nakanishi,
and Schlag~\cite{KNSKG2012} obtained the same trichotomy for even data
in the one-dimensional Klein--Gordon equation. For the mass-critical generalized KdV equation, the blow-up/soliton/exit
trichotomy~\cite{MMR14} and the associated threshold manifold~\cite{MMNR16}
describe the dynamics near the soliton for initial data satisfying a
decay condition on the right. In the exit case, the subsequent
dynamics are not determined by the trichotomy alone.

The dynamical classifications of the radial NLS equation and the NLKG equation are based upon spatially uniform decay and finite propagation speed, respectively, which are unavailable for the Boussinesq equation. In this paper, we develop a reference-trajectory comparison method better suited to the global analysis of the Boussinesq equation. This method may also apply to a broader class of dispersive Hamiltonian systems.
\subsection{Main result}

To state our result, we measure proximity to the orbit generated by
translations and sign changes of $\q$. Set
\begin{equation}\label{eq:orbit}
 \Sc=\{\varsigma \q(x-a):a\in\R,\ \varsigma=\pm1\},\qquad
 d_0(\vec u)=\dist_\X(\vec u,\Sc),
\end{equation}

\Needspace{10\baselineskip}
\begin{thm}[Global dynamics near the standing-wave orbit]
\label{thm:classification}
Fix $p>6$. There exist constants $\eps_0,C>0$ with the following property.
Let $\vec u(t)$ be the maximal solution on $(T_-,T_+)$ with real initial
state $\vec u_0\in\X$ satisfying $\eps=d_0(\vec u_0)<\eps_0$.
In each time direction, the solution has exactly one of the following
behaviors.
\begin{enumerate}
\item \emph{Trapping.}
\[
 T_\pm=\pm\infty,\qquad
 \sup_{\pm t\ge0}d_0(\vec u(t))\le C\eps.
\]
\item \emph{Scattering.} There exists $\vec u_\pm\in\X$ such that
\[
 T_\pm=\pm\infty,\qquad
 \norm{\vec u(t)-\UU(t)\vec u_\pm}_\X\longrightarrow0
 \quad(t\to\pm\infty).
\]
\item \emph{Blow-up.}
\[
 |T_\pm|<\infty,\qquad
 \norm{\vec u(t)}_\X\longrightarrow\infty
 \quad(t\to T_\pm).
\]
\end{enumerate}
\end{thm}

The classification applies to every solution starting sufficiently close
to the standing-wave orbit, with no further assumptions on the initial data.
The initial energy may lie on either side of the ground-state level $E_Q:=E(\q)$.

In earlier work with Zhang~\cite{LWZ2026}, we established a
two-sided global classification of even--odd solutions satisfying
$E(\vec u_0)<E_Q+\varepsilon_E^2$, where $\varepsilon_E>0$ is
sufficiently small. Here we obtain an
analogous classification for general solutions starting sufficiently
close to the standing-wave orbit. The two proofs take truly different approaches to establishing the scattering alternative

A trapped solution always stays near the standing-wave orbit in the corresponding time direction.
For a departing solution, the signs at the first exit determine
whether it scatters or blows up. We use the variational functionals
\begin{align}
 K_1(u,v)&=\norm{(u,v)}_\X^2-\norm u_{p+2}^{p+2},\label{eq:K1}\\
 K_2(u,v)&=\tfrac32\norm{u_x}_2^2
       +\tfrac12(\norm u_2^2+\norm v_2^2)
       -\tfrac{p+1}{p+2}\norm u_{p+2}^{p+2}.\label{eq:K2}
\end{align}
These are the derivatives of $E$ at $\lambda=1$ along the scalings
$\lambda\vec u(x)$ and $\lambda\vec u(\lambda x)$, respectively.
An exit is called positive or negative according to the common sign
of $K_1$ and $K_2$ at the first exit time.

\begin{Remark}[Exit criterion]
\label{rem:exit-criterion}
We shall introduce a continuous distance function \(d_Q\), equivalent to \(d_0\) and invariant under sign changes and translations. It is better suited to the subsequent analysis. For some suitable \(R_0>0\), one can prove that a solution is trapped in a given time direction if and only if it stays in \(\{d_Q<R_0\}\) in that direction (see Section~\ref{sec:completion}). At the first exit, $K_1$ and $K_2$ have the same strict sign. A positive exit ($K_1>0$) yields scattering, while a negative
exit ($K_1<0$) yields finite-time blow-up and precludes any subsequent return
to $\{d_Q\le R_0\}$ in that direction.
\end{Remark}

\begin{Remark}[Power restriction $p>6$]
\label{rem:power-restriction}
The restriction \(p>6\) in our scattering argument appears to be technical.
It gives $\widetilde p>6$ and $\widetilde q<\infty$
in~\eqref{eq:Sspace}, allowing us to control low frequencies in the
scattering estimates used in Lemma~\ref{ind:threshold-precompact}. Moreover, the restriction \(p\ge6\)
is used in the proof of \cite[Proposition~3.4]{LWZ2026} to absorb the nonlinear error in the virial identity and obtain a time-integrable source in the energy space. The endpoint $p=6$ and nearby powers in the even--odd setting are
treated in~\cite[Appendix~C]{LWZ2026}. For general data, we prove the classification when \(p>6\) and do not pursue the case \(p\le6\) here.
\end{Remark}

\begin{cor}[Topological partition near the standing-wave orbit]
\label{cor:topological-partition}
For the constants $\eps_0,C$ in Theorem~\ref{thm:classification}, let
\[
 \mathcal U_{\eps_0}:=\{\vec u_0\in\X:d_0(\vec u_0)<\eps_0\}.
\]
Writing $T_+=T_+(\vec u_0)$ for the forward maximal lifespan, define
\begin{equation}\label{eq:forward-dynamical-sets}
 \begin{aligned}
 \mathcal T_+&:=\left\{\vec u_0\in\mathcal U_{\eps_0}:T_+=\infty,
       \ \sup_{t\ge0}d_0(\vec u(t))\le C d_0(\vec u_0)\right\},\\
 \mathcal S_+&:=\{\vec u_0\in\mathcal U_{\eps_0}:
       \vec u\text{ scatters forward in }\X\},\\
 \mathcal B_+&:=\{\vec u_0\in\mathcal U_{\eps_0}:0<T_+<\infty\}.
 \end{aligned}
\end{equation}
Then
\begin{equation}\label{eq:topological-partition}
 \mathcal U_{\eps_0}
   =\mathcal T_+\,\cup\,\mathcal S_+\,\cup\,\mathcal B_+,
 \qquad
 \mathcal T_+\ne\varnothing,\quad
 \mathcal S_+\ne\varnothing,\quad
 \mathcal B_+\ne\varnothing.
\end{equation}
In the topology on $\mathcal U_{\eps_0}$ induced by $\X$, the
scattering and blow-up sets $\mathcal S_+$ and $\mathcal B_+$ are
open, and the trapping set $\mathcal T_+$ is closed.
The same assertions hold for the backward classes
$\mathcal T_-,\mathcal S_-,\mathcal B_-$. Each of the nine
intersections of a forward class with a backward class contains
initial data at arbitrarily small positive distance from $\Sc$.
\end{cor}

The realization of all nine pairs follows from
\cite[Remark~1.1 and Section~5.4]{LWZ2026} together with
Theorem~\ref{thm:classification}.
In particular, the corollary yields solutions that scatter in one time
direction and blow up in the other. Such transitions occur in arbitrarily small neighborhoods of the standing-wave orbit.

The local geometry of the trapped classes $\mathcal T_\pm$ is governed by
the stable, unstable, and center directions of the linearized flow.

\begin{Remark}[Trapping and invariant manifolds]
\label{rem:trapping-manifolds}
Forward and backward trapping have a geometric interpretation in terms
of local center-stable and center-unstable manifolds, which is related to the
invariant-manifold frameworks of Bates and Jones~\cite{BJ1989},
Nakanishi and Schlag~\cite{NSmanifolds2012}, and Jin, Lin, and Zeng~\cite{JLZ2019}.
Since the linearized evolution about the standing wave has one unstable and one stable direction (see Section~\ref{sec:spectral}), a corresponding invariant-manifold construction would identify the forward and backward trapped sets as local manifolds $\mathcal M^{\rm cs}$ and $\mathcal M^{\rm cu}$ of codimension one, with tangent spaces at $\q$ given by
\[
 \begin{aligned}
 T_{\q}\mathcal M^{\rm cs}
   &=\operatorname{span}\{\evminus\}\oplus\Pi_C\X,\\
 T_{\q}\mathcal M^{\rm cu}
   &=\operatorname{span}\{\ep\}\oplus\Pi_C\X.
 \end{aligned}
\]
Here the eigenvectors $\epm$ and the center projection $\Pi_C$ are defined in Section~\ref{sec:spectral}.
Time reversal
$\mathcal R[(u,v)^T]=(u,-v)^T$ interchanges the two trapped classes.
Trapping means that the solution remains uniformly close to the
standing-wave orbit, while its spatial center may vary with time.
For the traveling waves $\vec u_c(t)=\vec Q_c(x-ct)$ in
\eqref{eq:introtravel}, smooth dependence on $c$ gives
\[
 \norm{Q_c-Q}_{H^1}=O(c^2),\qquad
 d_0(\vec u_c(t))=d_0(\vec Q_c)=O(|c|)\quad(c\to0).
\]
Thus small nonzero speeds give trapped solutions with nonzero momentum
and a fixed positive distance from the standing-wave orbit. The
traveling-wave equation and its Pohozaev identity also give
\[
 K_1(\vec Q_c)=2c^2\norm{Q_c}_2^2>0,\qquad
 K_2(\vec Q_c)=c^2\norm{Q_c}_2^2>0.
\]
Their constant nonzero $L^{p+2}$ norm excludes scattering. Hence
trapping does not imply convergence to a fixed translate of $\q$,
and positivity of $K_j$ alone does not imply scattering: the exit
hypothesis in Proposition~\ref{prop:positive} is essential.
\end{Remark}
\subsection{Main difficulties and the reference-trajectory method}\label{subsec:intro-method}
The basic idea behind our classification comes from the work of
Nakanishi and Schlag on the nonlinear Schr\"odinger equation and
the Klein--Gordon equation~\cite{NSKG2011,NSKG2012,NS2012}.
Their one-pass theorem
rules out a return to the solitary-wave neighborhood after ejection,
so the variational functionals keep a fixed sign.
Building on this theorem, they combine concentration--compactness
with the scattering result below $E_Q$ to show that solutions with
a positive exit scatter. After a negative exit, finite-time blow-up
follows from a localized virial argument for the nonlinear
Schr\"odinger equation and from the Payne--Sattinger argument for
the Klein--Gordon equation.

A central difficulty in proving Theorem~\ref{thm:classification}
is to establish scattering after a positive exit. For the Boussinesq
equation, however, two obstacles arise in adapting their scattering
argument. The first is to prove a one-pass theorem for positive
exits. Its proof requires
control of the localized virial errors between the exit and a
possible return. For this purpose, Nakanishi and Schlag
use radial Sobolev estimates for the nonlinear Schr\"odinger equation
and finite propagation speed for the Klein--Gordon equation.
In one dimension, an $H^1$ bound does not give the required uniform
spatial decay, and the Boussinesq flow lacks finite propagation speed.
The second arises in the concentration--compactness argument,
which would require scattering below $E_Q$ for general data in the
positive potential well ($K_1>0$). The usual approach is
to rule out a critical solution by a localized virial argument.
To this end, one typically reduces the
problem to zero momentum by a change of frame. However, the same
argument is difficult to carry out for the Boussinesq equation,
which has neither Galilean nor Lorentz invariance.

To overcome these difficulties, we develop a reference-trajectory
comparison method. It reduces the proof of scattering for all
solutions with a positive exit to that for a single reference solution. Inspired by the special threshold
solutions in~\cite{DM2009,DR2010}, we construct an even--odd reference
solution $\vec u_*(t)$ on the unstable branch, such that
\[
 \vec u_*(t)\to\q\quad\text{in }\X\text{ as }t\to-\infty
 \qquad\text{and}\qquad E(\vec u_*)=E_Q.
\]
We then prove that $\vec u_*(t)$ scatters forward by combining a
localized virial estimate with the compactness result from our
earlier work with Zhang~\cite[Lemma~B.1]{LWZ2026}.

We next transfer this scattering result to every solution with a
positive exit.
The key is to establish a uniform error bound on the difference between
the reference solution and each positive-exit solution. Set $\eps=d_0(\vec u_0)$ and $b=\eps^{2/3}$.
In modulation coordinates, let $t_b$ be the first time that the amplitude
of the unstable mode $\ep$ reaches $b$ (see Lemma~\ref{lem:intermediate}).
Accordingly, let $\tau_b$ be the unique negative time at which the
reference solution $\vec u_*$ has the same unstable amplitude
(see Lemma~\ref{lem:canonical}). More precisely,
\[
 \begin{aligned}
 \varsigma\vec u(t_b,\cdot+y)=\q+b\ep+O_\X(\eps),\quad
 \vec u_*(\tau_b)=\q+b\ep+O_\X(b^2).
 \end{aligned}
\]
Here $y\in\R$ and $\varsigma=\pm1$ are the center and sign of the
standing wave selected by modulation at $t_b$. Both perturbations have the same leading term $b\ep$.
Keeping the translation $y$ fixed, we show that for some $t_a$
between $t_b$ and the first exit time $\tau_{\rm out}$,
\[
 \norm{\varsigma\vec u(t_a,\cdot+y)-\vec u_*(\tau)}_\X
 \le C\eps^{1/3},\qquad \tau=\tau_b+(t_a-t_b).
\]
Here $\vec u_*(\tau)$ lies on a fixed compact segment $\mathcal K_+$
of the reference trajectory (see Proposition~\ref{prop:positive}).
By compactness of $\mathcal K_+$ and openness of the scattering set,
all solutions starting within a fixed distance $\rho_*>0$ of
$\mathcal K_+$ scatter forward. For $C\eps_0^{1/3}<\rho_*$, the comparison estimate
therefore implies that $\varsigma\vec u(t_a,\cdot+y)$ generates a
forward-scattering solution. Scattering is invariant under translations
and sign changes, so $\vec u$ also scatters forward.
This comparison avoids the need to prove either a one-pass theorem
for positive exits or scattering below $E_Q$ for general data.

For a negative exit at $t_0$, by contrast, we use a one-pass
argument. Suppose the solution first returns to $d_Q=R_0$ at $t_1$.
In order to rule out such a return, we introduce the following virial
functional with a low-frequency cutoff
\[
 \mathcal T_\nu(t)
 =\pair{\partial_x^{-1}(I-\Pi_\nu)u(t_0)
          +\int_{t_0}^t v(s)\dd s}{\,v(t)-v(t_1)},
\]
where $\Pi_\nu$ is the Fourier projection onto $|\xi|\le\nu$,
with $0<\nu\le1$. The cutoff is needed because
$\partial_x^{-1}u(t_0)$ need not belong to $L^2$.
Subtracting $v(t_1)$ ensures that
$\mathcal T_\nu(t_1)=0$. Since $K_1<0$ throughout $[t_0,t_1]$,
the main term $2\norm v_2^2-K_1$ in
$\frac{\dd}{\dd t}\mathcal T_\nu(t)$ is positive
(see the virial identity~\eqref{eq:Tridentity}).
For $\nu=R_0$, we obtain
\[
 0<c\le \mathcal T_\nu(t_1)-\mathcal T_\nu(t_0)
      =-\mathcal T_\nu(t_0)\le C\sqrt{R_0}.
\]
Local ejection and the variational estimates give the lower
bound (see~\eqref{eq:Trgain}), while the upper bound follows from the direct
estimate of $\mathcal T_\nu(t)$ at $t_0$. Since $c$ and $C$ are independent of $R_0$,
these bounds lead to a contradiction for sufficiently small $R_0$.
Thus the solution cannot return. More precisely,
Proposition~\ref{prop:noreturn} gives
\[
 d_Q(\vec u(t))>R_0
 \qquad\text{and}\qquad
 K_1(\vec u(t))\le -cR_0
 \qquad(t_0<t<T_+).
\]
Furthermore, a regularized version of Levine's concavity
argument~\cite{Levine1974} yields finite-time blow-up
(see Lemma~\ref{lem:blowup}).

Finally, if the solution never exits, Proposition~\ref{prop:trapped}
gives $d_0(\vec u(t))\le C\eps$ for all $t\ge0$. This is precisely
the trapping alternative in Theorem~\ref{thm:classification}.
The backward classification follows by time reversal.

\medskip
\noindent\textbf{Organization of the paper.}
Section~\ref{sec:preliminaries} collects the spectral, scattering, and
variational estimates. In Section~\ref{sec:scattering}, we construct
the reference solution and prove that it scatters forward.
Section~\ref{sec:local} describes the dynamics near the standing-wave
orbit. We use these results in Section~\ref{sec:global} to analyze
both types of exit and complete the proofs of the main theorem and
its corollary.

\medskip
\noindent\textbf{Notation.}
We write $\vec u(t)$ for the solution with initial data $\vec u_0$
and $P\vec u=u$ for its first component. We denote the norms in
$L^r(\R)$ and $\X$ by $\norm{\cdot}_r$ and $\norm{\cdot}_\X$,
respectively. The real inner product on $\X$ is
\[
 \pair zw_\X
 =\int_\R((\partial_x z_1)(\partial_x w_1)+z_1w_1+z_2w_2)\dd x.
\]
Unless otherwise indicated, $\pair{\cdot}{\cdot}$ denotes the real
$L^2$ pairing or its extension by duality. We set
$M(\vec h)=\norm{\vec h}_\X^2$ and $V_p(h)=\norm h_{p+2}^{p+2}$.

We write $a\lesssim b$ if $a\le Cb$ for some $C>0$, and $a\asymp b$
if $a\lesssim b$ and $b\lesssim a$. We use $O_\X(b)$ for a term
whose norm in $\X$ is at most $Cb$. The implicit constants may depend on $p$ and
the fixed radii, but are independent of the center, the residence
time, and the initial distance $\eps$.

The translation $\T_a h(x)=h(x-a)$ acts on both components.
The subscript ${\rm fr}$ indicates that the spatial translation is
held fixed throughout the comparison. For $h\in L^1\cap L^2$, we use
the Fourier transform
$\mathscr F_xh(\xi)=\widehat h(\xi)=(2\pi)^{-1/2}\int_\R e^{-ix\xi}h(x)\dd x$.
By Plancherel's theorem, it extends to a unitary operator on $L^2$.
For the spectral coefficients and the projection $\Pi_C$, see
Section~\ref{sec:spectral}. We define the scattering spaces in
Section~\ref{subsec:scattering-tools} and the modulated perturbation
$\vec\eta$ in Section~\ref{sec:modulation}.

\section{Preliminaries}\label{sec:preliminaries}
We collect the spectral estimates, scattering tools, and variational
properties needed for Theorem~\ref{thm:classification}.

\subsection{Linearized operator on the energy space}\label{sec:spectral}
We retain both the hyperbolic modes and the translation mode of the
linearized equation; see \cite{LZ2022} for the spectral framework.
Let $L=1-\partial_x^2-(p+1)Q^p$, $\mathcal L=\operatorname{diag}(L,1)$, and
$\kvec=(Q',0)^T$. Define the continuous bilinear form
\begin{equation}\label{eq:Bform}
 \B(z,w)=\int_\R[(\partial_x z_1)(\partial_x w_1)+(1-(p+1)Q^p)z_1w_1+z_2w_2]\dd x,
 \qquad \Hq(z)=\B(z,z).
\end{equation}
Equivalently, $\B(z,w)=\pair{\mathcal L z}w$, with the right-hand side understood
as a dual pairing. We use the spectral results of \cite[Appendix~A]{Maulen2023}
and the linear Hamiltonian theory of \cite{LZ2022}, with the
normalizations specified below.

\begin{lem}
\label{lem:spectralfoundation}
The self-adjoint realization of $\mathcal L$ on $L^2\times L^2$, with domain
$H^2\times L^2$, has one simple negative eigenvalue, and
\[
 n^-(\mathcal L)=1,\qquad \ker\mathcal L=\operatorname{span}\{\kvec\},
 \qquad \sigma_{\rm ess}(\mathcal L)=[1,\infty).
\]
Here $n^-(\mathcal L)$ denotes the maximal dimension of a subspace of $\X$
on which $\Hq$ is negative definite.

The operator $J\mathcal L$ on $\X$, with domain $H^3\times H^2$, satisfies
\[
 \sigma(J\mathcal L)\setminus i\R=\{-\mu,\mu\},\qquad
 \ker(J\mathcal L)=\operatorname{span}\{\kvec\},
\]
where $\mu>0$ and both eigenvalues are algebraically simple. The
spectrum is taken in the complexification of $\X$. There are real,
smooth, exponentially decaying functions $\varphi_1$ and $\varphi_2$,
even and odd respectively, such that
\begin{equation}\label{eq:eigen}
 \begin{gathered}
 \ep=(\varphi_1,\varphi_2)^T,\qquad
 \evminus=(-\varphi_1,\varphi_2)^T,\qquad
 J\mathcal L\epm=\pm\mu\epm.
 \end{gathered}
\end{equation}
\end{lem}
\begin{Proof}
We first record the scalar input. The operator $L$ on $L^2$, with
domain $H^2$, has essential spectrum $[1,\infty)$ and kernel
$\operatorname{span}\{Q'\}$; see \cite[Appendix~A]{Maulen2023},
whose power exponent is $p+1$ in our notation. Since $LQ'=0$
and $Q'$ has exactly one zero, we conclude from Sturm oscillation that
there is exactly one simple negative eigenvalue. Its normalized eigenfunction
$\chi_0$ can be chosen positive and is even by reflection symmetry.
The asserted spectrum and kernel of $\mathcal L$ follow from its block
structure. Write $\vec\chi=(\chi_0,0)^T$ for the negative eigenvector.

We verify the hypotheses of the linear Hamiltonian theory on the
energy space explicitly. Set
\[
 \begin{aligned}
 \mathcal X_-=\operatorname{span}\{\vec\chi\},\qquad
 \mathcal X_+=\{(h,k)\in\X:
                 \pair h{\chi_0}=\pair h{Q'}=0\}.
 \end{aligned}
\]
On the scalar positive subspace the spectral gap gives
$\pair{Lh}h\ge c\norm h_2^2$. Hence, for $(h,k)\in\mathcal X_+$,
\[
 \norm h_{H^1}^2
 \le \pair{Lh}h+\bigl(1+(p+1)\norm{Q^p}_\infty\bigr)\norm h_2^2
 \lesssim \pair{Lh}h.
\]
Thus $\Hq(h,k)=\pair{Lh}h+\norm k_2^2\gtrsim\norm{(h,k)}_\X^2$.
The decomposition $\X=\mathcal X_-\oplus\ker\mathcal L\oplus\mathcal X_+$
verifies (H2) of~\cite{LZ2022} and identifies the form index.
Boundedness and symmetry of $\mathcal L:\X\to\X^*$ follow from
\eqref{eq:Bform}.

Identify $\X^*=H^{-1}(\R)\times L^2(\R)$ through the usual duality.
The operator $J:\X^*\supset D(J)\to\X$ has dense domain
\[
 D(J)=H^1(\R)\times H^2(\R),\qquad
 J(\ell_1,\ell_2)^T=(\partial_x\ell_2,\partial_x\ell_1)^T.
\]
We use the dual $J^*$ with $(\X^*)^*=\X$. By integration by parts,
$J\subset -J^*$. Testing the duality relation against smooth compactly
supported functions, we find
\[
 \ell\in D(J^*)\quad\Longrightarrow\quad
 \partial_x\ell_1\in L^2,\qquad\partial_x\ell_2\in H^1.
\]
The Fourier characterization of Sobolev spaces indicates
\[
  \|\ell_1\|_{H^1}
  \lesssim \|\ell_1\|_{H^{-1}}+\|\partial_x\ell_1\|_2.
\]
Together with the preceding derivative bounds and
$\ell\in H^{-1}\times L^2$, this estimate shows that $\ell\in D(J)$.
The reverse inclusion follows from $J\subset -J^*$, so
$D(J^*)=D(J)$, as required by (H1) of~\cite{LZ2022}.

For (H3), the annihilator of $\mathcal X_-\oplus\mathcal X_+$ in $\X^*$ is
\[
 \{\ell\in\X^*:\pair{\ell}{z}=0
    \text{ for all }z\in\mathcal X_-\oplus\mathcal X_+\}
 =\operatorname{span}\{(Q',0)^T\}\subset D(J).
\]
Here $(Q',0)^T$ acts by $(h,k)\mapsto\pair{Q'}h$, and the inclusion
follows from the smoothness and decay of $Q$.

To identify the off-axis eigenvalues, we use the negative
eigenmode of $-\partial_x^2L$ constructed in
\cite[Theorem~A.6 and Corollary~A.7]{Maulen2023}. The cited construction gives
$\mu>0$ and a real even function $\varphi_1$, with exponentially decaying derivatives,
such that $-\partial_x^2L\varphi_1=-\mu^2\varphi_1$.
Set $\varphi_2=\mu^{-1}(L\varphi_1)'$. Then $\varphi_2$ is odd, and
\[
 \varphi_2'=\mu\varphi_1,\qquad (L\varphi_1)'=\mu\varphi_2.
\]
These identities give \eqref{eq:eigen}.

By \cite[Theorems~2.2 and~2.3]{LZ2022}, the off-axis spectrum consists of
isolated eigenvalues and $\dim E^u=\dim E^s\le n^-(\mathcal L)=1$.
The vectors in \eqref{eq:eigen} span these generalized eigenspaces, so
$\pm\mu$ exhaust the off-axis spectrum and are algebraically simple.

Finally,
\[
 (J\mathcal L-J\mathcal A)(u,v)^{T}
   =(0,-\partial_x[(p+1)Q^pu])^{T}
\]
is a bounded operator on $\X$. The free generator has domain
$H^3\times H^2$, so the bounded-perturbation theorem gives the
same domain for $J\mathcal L$. Since $v,Lu\in L^2$ on this domain,
\[
 J\mathcal L(u,v)^T=0
 \quad\Longrightarrow\quad v'=0,\quad (Lu)'=0
 \quad\Longrightarrow\quad v=0,\quad Lu=0.
\]
The kernel assertion follows from the scalar kernel of $L$.
\end{Proof}

Hamiltonian antisymmetry gives
$\B(J\mathcal L z,w)=-\B(z,J\mathcal L w)$ on the generator domain. Applying
this identity with $z=w=\epm$ yields
$\B(\epm,\epm)=0$, hence
$\pair{L\varphi_1}{\varphi_1}=-\norm{\varphi_2}_2^2$.
The cross pairing is therefore positive, and a common rescaling gives
\begin{equation}\label{eq:normalization}
 \B(\epm,\epm)=0,\qquad\B(\ep,\evminus)=2\norm{\varphi_2}_2^2=1.
\end{equation}
The bounded spectral projections are
\begin{equation}\label{eq:projection}
 \begin{gathered}
 \lambda_+(z)=\B(\evminus,z),\quad\lambda_-(z)=\B(\ep,z),\quad
 \\
 \Pi_\pm z=\lambda_\pm(z)\epm,\quad\Pi_C=I-\Pi_+-\Pi_-.
 \end{gathered}
\end{equation}
For the remaining component $\vec\gamma=\Pi_Cz$,
$\Hq(z)=2\lambda_+(z)\lambda_-(z)+\Hq(\vec\gamma)$.

\begin{lem}\label{lem:coercive}
There exist constants $c,C>0$ such that every $\vec\gamma\in\X$
with $\B(\epm,\vec\gamma)=0$ and $\pair{P\vec\gamma}{Q'}=0$ satisfies
\begin{equation}\label{eq:coercive}
 c\norm{\vec\gamma}_\X^2\le\Hq(\vec\gamma)\le C\norm{\vec\gamma}_\X^2.
\end{equation}
\end{lem}
\begin{Proof}
The proof of Lemma~\ref{lem:spectralfoundation} gives
$\Hq(z)\ge c\norm z_\X^2$ when
$\pair z{\vec\chi}=\pair z{\kvec}=0$. We transfer this bound
to the hyperbolic orthogonality conditions in the statement.
Let $b=\pair{\ep}{\vec\chi}$. If $b=0$, the orthogonality of $\ep$ to
$\vec\chi$ and $\kvec$ would contradict coercivity, since its quadratic
form vanishes. The vector $z=b\vec\gamma-\pair{\vec\gamma}{\vec\chi}\ep$
is orthogonal to $\vec\chi$ and $\kvec$, while
\[
 \Hq(z)=b^2\Hq(\vec\gamma),\qquad
 \B(\evminus,z)=-\pair{\vec\gamma}{\vec\chi}.
\]
Combining the second identity with boundedness of $\B$ and coercivity on $z$,
we obtain
\[
 b^2\Hq(\vec\gamma)=\Hq(z)\gtrsim\norm z_\X^2
 \gtrsim\norm{\vec\gamma}_\X^2.
\]
Continuity of $\B$ gives the upper bound.
\end{Proof}

We orient $\varphi_1,\varphi_2$ so that
\begin{equation}\label{eq:kappa}
 \kappa:=\pair{L\varphi_1}Q>0.
\end{equation}
If this pairing vanished, $\q$ would satisfy both hyperbolic
orthogonality conditions and the translation orthogonality. By
Lemma~\ref{lem:coercive}, this contradicts
$\Hq(\q)=\pair{LQ}Q=-p\norm Q_{p+2}^{p+2}<0$.

\begin{lem}\label{lem:group}
The operator $J\mathcal L$ generates a strongly continuous group on $\X$, with
\begin{equation}\label{eq:groupbound}
 \norm{e^{tJ\mathcal L}\Pi_C}_{\X\to\X}\le C(1+|t|),\qquad
 \norm{e^{tJ\mathcal L}}_{\X\to\X}\le C_Le^{\mu t}\quad(t\ge0).
\end{equation}
\end{lem}
\begin{Proof}
The hypotheses of \cite[Theorem~2.2]{LZ2022} were verified in
the proof of Lemma~\ref{lem:spectralfoundation}.
The resulting invariant splitting is given by
\[
 \begin{gathered}
 E^u=\operatorname{span}\{\ep\},\qquad
 E^s=\operatorname{span}\{\evminus\},\qquad
 \\
 E^c=\{z\in\X:\B(z,\ep)=\B(z,\evminus)=0\}=\Pi_C\X.
 \end{gathered}
\]
The center growth exponent in that theorem satisfies
\[
 k_0\le1+2\bigl(n^-(\mathcal L)-\dim E^u\bigr)=1,
\]
so the center estimate in \eqref{eq:groupbound} follows. For $t\ge0$,
we combine the actions on $E^u$ and $E^s$ with the bounded projections to obtain
\[
 \norm{e^{tJ\mathcal L}}_{\X\to\X}
 \lesssim e^{\mu t}+e^{-\mu t}+1+t\lesssim e^{\mu t}.
\]

For later use, Hamiltonian antisymmetry also gives
\[
 \frac{\dd}{\dd t}\Hq(e^{tJ\mathcal L}z)=0
 \qquad(z\in D(J\mathcal L)).
\]
Density of $D(J\mathcal L)$ in $\X$ and continuity of the group and
the quadratic form extend this conservation law to every $z\in\X$.
The translation mode accounts for possible linear growth:
\[
 J\mathcal L(0,Q)^T=\kvec,\qquad J\mathcal L\kvec=0
 \quad\Longrightarrow\quad
 e^{tJ\mathcal L}(0,Q)^T=(0,Q)^T+t\kvec.
\]
\end{Proof}

The group estimate separates exponential growth and decay from the
at most linear growth caused by translation. We next estimate the
nonlinear remainder in the same energy space, so that the integral
equations used for the local dynamics require no additional
regularity.

\begin{lem}\label{lem:quadratic}
For $\vec\eta=(\eta,\zeta)^T$ let
\[
 n(\eta)=Q^{p+1}+(p+1)Q^p\eta-f(Q+\eta),\qquad
 \widetilde{\mathcal N}(\vec\eta)=(n(\eta),0)^T.
\]
On a fixed sufficiently small $\X$ ball, the quadratic and Lipschitz bounds are
\begin{gather}
 \norm{\NN(\vec\eta)}_\X\le C\norm{\vec\eta}_\X^2,\label{eq:Nquad}\\
 \norm{\NN(\vec\eta)-\NN(\widetilde{\vec\eta})}_\X
 \le C(\norm{\vec\eta}_\X+\norm{\widetilde{\vec\eta}}_\X)
                    \norm{\vec\eta-\widetilde{\vec\eta}}_\X.\label{eq:Nlip}
\end{gather}
\end{lem}
\begin{Proof}
By Taylor's formula,
$n(\eta)=-\eta^2\int_0^1(1-s)f''(Q+s\eta)\dd s$. Differentiating, we find
\begin{align*}
 n_x(\eta)={}&[f'(Q)+f''(Q)\eta-f'(Q+\eta)]Q'\\
 &+[f'(Q)-f'(Q+\eta)]\eta_x.
\end{align*}
The two brackets are $O(\eta^2)$ and $O(\eta)$, respectively, on the fixed
ball. By $H^1\hookrightarrow L^\infty$,
\[
 \norm{\NN(\vec\eta)}_\X=\norm{n_x(\eta)}_2
 \lesssim \norm\eta_\infty^2\norm{Q'}_2
       +\norm\eta_\infty\norm{\eta_x}_2
 \lesssim \norm\eta_{H^1}^2.
\]
For the difference, we have
\[
 \begin{aligned}
 |n_x(\eta)-n_x(\widetilde\eta)|
 \le{}& C\bigl(|\eta|+|\widetilde\eta|\bigr)
          |\eta-\widetilde\eta|\,|Q'|\\
 &+C|\eta-\widetilde\eta|\,|\eta_x|
  +C|\widetilde\eta|\,
       |\eta_x-\widetilde\eta_x|.
 \end{aligned}
\]
By $H^1(\R)\hookrightarrow L^\infty(\R)$ and $Q'\in L^2$, this yields
\[
 \|n_x(\eta)-n_x(\widetilde\eta)\|_2
 \le C\bigl(\|\eta\|_{H^1}+\|\widetilde\eta\|_{H^1}\bigr)
       \|\eta-\widetilde\eta\|_{H^1}.
\]
Since $\NN(\vec\eta)=(0,n_x(\eta))^T$, this proves
\eqref{eq:Nlip}. 
\end{Proof}

\begin{Remark}[Trapping and invariant manifolds]
\label{rem:manifold-framework}
The trapped classes in Remark~\ref{rem:trapping-manifolds} have a
natural interpretation in terms of center-stable and center-unstable
manifolds near the standing-wave orbit. The spectral splitting and
nonlinear estimates above provide the main local ingredients for
such a construction: the center evolution grows at most linearly,
while the unstable and stable modes have exponential rates
$\pm\mu$, and the nonlinear remainder is $C^2$ from a neighborhood
of the origin in $\X$ to $\X$, with vanishing value and first
derivative at the origin.

Because solutions may drift along the translation orbit, a geometric
realization of the trapped classes requires an orbital
invariant-manifold construction. The approaches
of~\cite{NSmanifolds2012} and~\cite[Section~2.2]{JLZ2019} provide
frameworks for treating translation symmetry. In this paper, we
characterize trapping directly by the modulation estimates in
Section~\ref{sec:local}; we do not separately establish the
regularity of the corresponding invariant manifolds.
\end{Remark}

\subsection{Scattering estimates in the energy space}\label{subsec:scattering-tools}
We use the scattering space
\begin{equation}\label{eq:Sspace}
 \begin{gathered}
 \widetilde p=\frac{7p-6}{p},\qquad
 \widetilde q=\frac{21p-18}{p-6},\qquad
 \frac1{\widetilde r'}=\frac56-\frac1{\widetilde p},\\
 S(I)=L_t^{\widetilde p}L_x^{\widetilde q}(I\times\R),\qquad
 N(I)=L_t^{\widetilde r'}L_x^{\widetilde q'}(I\times\R).
 \end{gathered}
\end{equation}
These exponents satisfy $6<\widetilde p<7$, $21<\widetilde q<\infty$, and
$2/\widetilde p+1/\widetilde q=1/3$.
The estimates below establish scattering and its stability under
perturbations. We estimate both the
scalar spacetime norm, which controls nonlinear interactions, and the
Duhamel term in $\X$, which determines the asymptotic state.

Write $D=|\partial_x|$, $\Lambda=(1+D^2)^{1/2}$,
$\omega(D)=D\Lambda$, and $K(D)=D\Lambda^{-1}$.
The Hilbert transform $H$, with symbol $-i\sgn\xi$, satisfies
$H\partial_x=D$, $DH=-\partial_x$, and $H^2=-I$ on $L^2$.
For real states define
\[
 z(\vec u)=u-i\Lambda^{-1}Hv,\qquad
 Z(\vec u)=\Lambda z(\vec u)=\Lambda u-iHv,\qquad
 \mathcal G(t)=e^{-it\omega(D)}.
\]
The map $Z:\X\to L^2(\R;\mathbb C)$ is an isometry of real Hilbert
spaces: $u=\Lambda^{-1}\Re Z$, $v=H\Im Z$, and
$\|Z(\vec u)\|_2^2=\|\vec u\|_\X^2$. In these variables, Duhamel's formula reads
\begin{equation}\label{eq:complex-duhamel}
 Z(\vec u(t))=\mathcal G(t-t_0)Z(\vec u(t_0))
 +i\int_{t_0}^t \mathcal G(t-s)Df(u(s))\dd s.
\end{equation}
In particular, $Z(\UU(t)\vec u)=\mathcal G(t)Z(\vec u)$. The corresponding scalar formula is
\begin{equation}\label{eq:scalar-duhamel}
 u(t)=P\UU(t-t_0)\vec u(t_0)
 +\int_{t_0}^t K(D)\sin((t-s)\omega(D))f(u(s))\dd s.
\end{equation}
Recall that $P[(u,v)^T]=u$ and $f(s)=|s|^ps$. We use
$J\mathcal N(\vec u)=(0,-\partial_xf(u))^T$ for the nonlinear source.

The curvature of the phase vanishes at the origin. A Fourier weight
compensates for this low-frequency degeneracy in the following linear
estimates, which follow from the work of Gustafson, Nakanishi, and
Tsai~\cite{GNT2006}.

\begin{lem}\label{lem:weighted-linear}
If $2<a,b<\infty$ and $2/a+1/b=1/2$, then
\begin{equation}\label{eq:weighted-homogeneous}
 \|\mathcal G(t)h\|_{L_t^aL_x^b(\R\times\R)}
 \le C_{a,b}\|K(D)^{-1/a}h\|_2.
\end{equation}
By duality,
\begin{equation}\label{eq:weighted-dual}
 \left\|\int_I \mathcal G(-s)F(s)\dd s\right\|_2
 \le C_{a,b}\|K(D)^{-1/a}F\|_{L_t^{a'}L_x^{b'}(I)}.
\end{equation}
For $2<r<\infty$ and $t\ne0$,
\begin{equation}\label{eq:weighted-source-dispersive}
 \|K(D)\mathcal G(t)g\|_r
 \le C_r|t|^{-\nu_r}\|g\|_{r'},
 \qquad \nu_r=\frac12-\frac1r.
\end{equation}
The same estimates hold for $\mathcal G(-t)$. For the dual estimate,
we first take sources smooth and compactly supported in time and
Schwartz in space, with spatial Fourier support in a compact set
away from zero. The source operator extends by continuity in the
weighted norm on the right-hand side of \eqref{eq:weighted-dual}.
\end{lem}
\begin{Proof}
In dimension one, the dilation $\xi\mapsto\sqrt2\xi$ sends the phase
and weight in \cite[Theorem~2.1]{GNT2006} to $2\omega(\xi)$ and
$K(\xi)$. Rescale time to remove the factor $2$. The homogeneous
bound, $\dot B^0_{b,2}\hookrightarrow L^b$, and
\[
 -\tfrac12\left(\tfrac12-\tfrac1b\right)=-\tfrac1a
\]
give \eqref{eq:weighted-homogeneous}. Apply it to $K^{1/a}h$ and
dualize, extending the source by zero outside $I$, to obtain
\eqref{eq:weighted-dual}.

For \eqref{eq:weighted-source-dispersive}, part~(i) of the same theorem
and the Besov embeddings give
\[
 \|K(D)\mathcal G(t)g\|_r
 \lesssim |t|^{-\nu_r}\|K(D)^{1-\nu_r}g\|_{\dot B^0_{r',2}}
 \lesssim |t|^{-\nu_r}\|g\|_{r'}.
\]
Indeed, $K^{1-\nu_r}(\xi)$ is a bounded $L^{r'}$ multiplier,
$L^{r'}\hookrightarrow\dot B^0_{r',2}$, and
$\dot B^0_{r,2}\hookrightarrow L^r$. Here $\dot B^0_{r,2}$ denotes
the homogeneous Besov space with square summation over frequency shells.
Frequency truncation away from zero and density justify the stated
extensions; complex conjugation covers $\mathcal G(-t)$.
\end{Proof}

\begin{lem}\label{lem:scattering-estimates}
The constants in the following estimates are independent of the time
interval. For $\vec u\in\X$,
\begin{equation}\label{eq:fullhomSdetail}
 \|P\UU(t)\vec u\|_{S(\R)}\le C\|\vec u\|_\X.
\end{equation}
For a scalar source $g$ supported on $I$,
\begin{equation}\label{eq:fullinhomSdetail}
 \left\|\int_{\substack{s<t\\s\in I}}
 K(D)\sin((t-s)\omega(D))g(s)\dd s\right\|_{S(\R)}
 \le C\|g\|_{N(I)}.
\end{equation}
The same estimate holds with $s>t$ or with the integral over all of $I$.
The nonlinear estimates below use the exponents
\[
 \theta_2=\frac{5\widetilde p}{6},\qquad \theta_1=\theta_2-1,
 \qquad \sigma_j=p+1-\theta_j\quad(j=1,2).
\]
If $B_I=\sup_I\|\vec u(t)\|_\X$ and
$s_I=\|u\|_{S(I)}$, then
\begin{equation}\label{eq:scalar-source}
 \|f(u)\|_{N(I)}
 \le C_pB_I^{\sigma_1}s_I^{\theta_1},
\end{equation}
and, for $[t_1,t_2]\subset I$,
\begin{equation}\label{eq:fulltaildetail}
 \left\|\int_{t_1}^{t_2}\UU(-s)J\mathcal N(\vec u(s))\dd s\right\|_\X
 \le C_pB_I^{\sigma_2}
              \|u\|_{S([t_1,t_2])}^{\theta_2}.
\end{equation}
All four exponents $\theta_j,\sigma_j$ are positive, and $\theta_j>1$.
\end{lem}
\begin{Proof}
Take $1/b_0=1/\widetilde q+1/6$, so
$2/\widetilde p+1/b_0=1/2$ and $2<b_0<\widetilde q<\infty$.
Homogeneous Sobolev embedding and \eqref{eq:weighted-homogeneous} give
\[
 \|P\UU(t)\vec u\|_{S(\R)}
 \lesssim\|K(D)^{-1/\widetilde p}D^{1/6}\Lambda^{-1}Z(\vec u)\|_2
 \lesssim\|\vec u\|_\X.
\]
The last multiplier has orders $1/6-1/\widetilde p>0$ at zero and
$-5/6$ at infinity. Estimate
\eqref{eq:weighted-source-dispersive}, applied to the two half-waves
in the sine, gives
\[
 \|K(D)\sin((t-s)\omega(D))g\|_{\widetilde q}
 \le C|t-s|^{-\nu}\|g\|_{\widetilde q'},\qquad
 \nu=\frac12-\frac1{\widetilde q}
      =\frac2{\widetilde p}+\frac16.
\]
Since $0<\nu<1$ and
$1/\widetilde p=1/\widetilde r'-(1-\nu)$, the time
Hardy--Littlewood--Sobolev inequality proves
\eqref{eq:fullinhomSdetail}. Restricting the nonnegative scalar kernel to
either time ordering preserves the estimate.

For the nonlinear estimates, choose $m,m_1$ by
\begin{equation}\label{eq:interpolation-exponents}
 \frac1{\widetilde q'}=\frac{\theta_1}{\widetilde q}
                  +\frac{\sigma_1}{m},\qquad
 \frac56=\frac12+\frac{\theta_2}{\widetilde q}
                  +\frac{p-\theta_2}{m_1}.
\end{equation}
These exponents lie in the range of the energy-space Sobolev embedding.
Indeed,
\[
 p-\theta_2=1+\frac{(p-6)(6p-5)}{6p}>1,\qquad
 0<\frac{\theta_2}{\widetilde q}<\frac13,
\]
and hence
\[
 m=\frac{p+2-\theta_2}{1-\theta_2/\widetilde q}>3,\qquad
 m_1=\frac{p-\theta_2}{1/3-\theta_2/\widetilde q}>3.
\]
Spatial and temporal H\"older inequalities apply because
$1/\widetilde r'=\theta_1/\widetilde p$, proving
\eqref{eq:scalar-source}.

For the energy-space estimate, apply \eqref{eq:weighted-dual} with
the admissible pair $(a,b)=(6,6)$ in \eqref{eq:complex-duhamel}:
\[
 \left\|\int_{t_1}^{t_2}\mathcal G(-s)Df(u(s))\dd s\right\|_2
 \le C\|K^{-1/6}Df(u)\|_{L_t^{6/5}L_x^{6/5}}.
\]
Using the $L^{6/5}$ multiplier $K^{5/6}$ and the identity
$K^{-1/6}D=K^{5/6}\Lambda$, we apply the chain rule to obtain
\[
 \|K^{-1/6}Df(u)\|_{6/5}
 \lesssim\|f(u)\|_{W^{1,6/5}}
 \lesssim\|u\|_{H^1}\|u\|_{3p}^p.
\]
With $\vartheta=\theta_2/p$, interpolate using
$\vartheta/\widetilde p=5/(6p)$ and \eqref{eq:interpolation-exponents}:
\[
 \|u\|_{L_t^{6p/5}L_x^{3p}(I)}
 \lesssim B_I^{1-\vartheta}s_I^\vartheta.
\]
The isometry $Z$ gives \eqref{eq:fulltaildetail}. The estimates extend
from smooth frequency-truncated functions by density.
\end{Proof}

Under a uniform energy-space bound, estimate~\eqref{eq:fulltaildetail}
shows that a finite scalar $S$ norm suffices for scattering in $\X$.
The following criterion will be used in the compactness argument.

\begin{lem}\label{lem:strongS}
Let $\vec u$ be a solution on $[0,\infty)$ with
\[
 B:=\sup_{t\ge0}\|\vec u(t)\|_\X<\infty,
 \qquad \|u\|_{S([0,\infty))}<\infty.
\]
Then there is a scattering state $\vec u_+\in\X$ such that
\begin{equation}\label{eq:strong-scattering-tail}
 \|\vec u(t)-\UU(t)\vec u_+\|_\X
 \le C_p B^{\sigma_2}\|u\|_{S([t,\infty))}^{\theta_2}
 \longrightarrow0\qquad (t\to\infty).
\end{equation}
The analogous statement holds in negative time.
\end{lem}
\begin{Proof}
By Duhamel's formula and \eqref{eq:fulltaildetail}, for $t_2\ge t_1\ge0$,
\[
 \|\UU(-t_2)\vec u(t_2)-\UU(-t_1)\vec u(t_1)\|_\X
 \le C_p B^{\sigma_2}\|u\|_{S([t_1,\infty))}^{\theta_2}
 \longrightarrow0\qquad(t_1\to\infty).
\]
Here the tail norm tends to zero since $\widetilde p<\infty$. The
resulting limit is
\[
 \vec u_+=\vec u(0)+\int_0^\infty\UU(-s)J\mathcal N(\vec u(s))\dd s.
\]
Let $t_2\to\infty$ and use the isometry of $\UU(t_1)$ to obtain
\eqref{eq:strong-scattering-tail}.
\end{Proof}

We next show that scattering persists under small changes of the
initial state. The proof uses smallness of the free $S$ norm on a
sufficiently late time tail.

\begin{lem}\label{lem:scopen}
Given $B>0$, take $\delta=\delta(B,p)>0$ sufficiently small. If the
initial datum $\vec u_0\in\X$ satisfies
\[
 \|\vec u_0\|_\X\le B,\qquad
 \|P\UU(t)\vec u_0\|_{S([0,\infty))}\le\delta,
\]
then the solution with $\vec u(0)=\vec u_0$ exists on $[0,\infty)$,
scatters in $\X$ as $t\to\infty$, and satisfies
\[
 \sup_{t\ge0}\|\vec u(t)\|_\X\le 2B,\qquad
 \|u\|_{S([0,\infty))}\le 2\delta.
\]
Strong scattering in either time direction implies a finite $S$ norm on
the corresponding half-line.

The set of initial data that scatter forward is open in $\X$. For each
compact subset $\mathcal K$ of this set, there are $\rho,C>0$ such that
every solution with $\dist_\X(\vec u_0,\mathcal K)<\rho$ scatters forward
and satisfies
\[
 \sup_{t\ge0}\|\vec u(t)\|_\X+\|u\|_{S([0,\infty))}\le C.
\]
\end{lem}
\begin{Proof}
Let $\vec u(t)$ be the solution with initial state $\vec u(0)=\vec u_0$.
On a finite interval $[0,L]$ inside the maximal lifespan put
$B_L=\sup_{[0,L]}\|\vec u\|_\X$,
$s_L=\|u\|_{S([0,L])}$, and
$\delta_{\rm lin}=\|P\UU(t)\vec u_0\|_{S([0,\infty))}$.
On this interval, the scalar and energy-space estimates give
\begin{gather}
 s_L\le\delta_{\rm lin}
                   +C_pB_L^{\sigma_1}s_L^{\theta_1},
                   \label{eq:Sbootstrap}\\
 B_L\le B
                   +C_pB_L^{\sigma_2}s_L^{\theta_2}.
                   \label{eq:Xbootstrap}
\end{gather}
Choose $\delta>0$ sufficiently small. Since $\theta_1>1$ and
$\theta_2>0$, \eqref{eq:Sbootstrap}--\eqref{eq:Xbootstrap} improve
\[
 B_L\le2B,\quad s_L\le2\delta
 \quad\Longrightarrow\quad
 B_L\le3B/2,\quad s_L\le4\delta/3.
\]
The norms are continuous in $L$ and start inside the bootstrap region.
The resulting uniform bound on $B_L$ excludes a finite endpoint by
the local theory in Section~\ref{sec:main}. The uniform bound on $s_L$
then gives scattering by Lemma~\ref{lem:strongS}.

Let $\vec v$ scatter to $\vec u_+$. Its energy-space norm is bounded, say
by $B_0$. By \eqref{eq:fullhomSdetail} and the group law,
\[
 \|P\UU(s)\vec v(T)\|_{S(s\ge0)}
 \le\|P\UU(t)\vec u_+\|_{S(t\ge T)}
       +C\|\vec v(T)-\UU(T)\vec u_+\|_\X\longrightarrow0.
\]
Set $\delta_*=\delta(B_0+2,p)$ and choose $T$ with
$\|P\UU(s)\vec v(T)\|_{S(s\ge0)}<\delta_*/4$. Finite-time continuous
dependence and \eqref{eq:fullhomSdetail} give a neighborhood of
$\vec v(0)$ whose solutions exist to $T$ and satisfy
\[
 \sup_{[0,T]}\|\vec u\|_\X<B_0+2,\qquad
 \|P\UU(s)\vec u(T)\|_{S(s\ge0)}<\delta_*.
\]
Apply the small-free-evolution result at $T$. Sobolev embedding bounds
the $S$ norm on $[0,T]$. The finite $S$ norm for backward-scattering
solutions follows by time reversal.

For each $\vec z\in\mathcal K$, choose $r_{\vec z}>0$ so that the
forward-scattering conclusion and a uniform bound hold on
$B_\X(\vec z,2r_{\vec z})$. Take a finite subcover
$\{B_\X(\vec z_i,r_i)\}_{i=1}^N$ of $\mathcal K$, and let $C_i$ be the
bound on $B_\X(\vec z_i,2r_i)$. Set $\rho=\min_i r_i$ and $C=\max_i C_i$.
If $\dist_\X(\vec u_0,\mathcal K)<\rho$, choose $\vec z\in\mathcal K$
with $\norm{\vec u_0-\vec z}_\X<\rho$. For a ball $B_\X(\vec z_i,r_i)$
containing $\vec z$, the triangle inequality gives
$\norm{\vec u_0-\vec z_i}_\X<\rho+r_i\le2r_i$.
\end{Proof}

\subsection{Finite-interval and endpoint estimates}
The threshold compactness argument in Section~\ref{sec:scattering}
uses the following finite-interval version of Lemma~\ref{lem:scopen},
with data at either endpoint.

\begin{cor}[Finite-interval bootstrap]\label{cor:auditfinite}
Let $I=[a,b]$ be a finite interval, $t_0\in\{a,b\}$, and $B>0$. Take
$\delta=\delta(B,p)$ as in Lemma~\ref{lem:scopen}. If $\vec u_0\in\X$
satisfies
\[
 \|\vec u_0\|_\X\le B,\qquad
 \|P\UU(t-t_0)\vec u_0\|_{S(I)}\le\delta,
\]
then the solution with $\vec u(t_0)=\vec u_0$ exists throughout $I$ and
satisfies
\[
 \sup_{t\in I}\|\vec u(t)\|_\X\le 2B,\qquad \|u\|_{S(I)}\le 2\delta.
\]
These bounds are independent of $I$.
\end{cor}
\begin{Proof}
For $t_0=a$, apply \eqref{eq:Sbootstrap}--\eqref{eq:Xbootstrap} on
$[a,a+L]\subset I$, using the free $S$ norm on $I$ in place of
$\delta_{\rm lin}$. The bootstrap and the continuation criterion give
the conclusion. For $t_0=b$, apply the forward argument on $[0,b-a]$
to $\mathcal R\vec u(b-t)$. The identities
$\UU(t)\mathcal R=\mathcal R\UU(-t)$ and $P\mathcal R=P$ preserve the
free $S$ norm under time reversal.
\end{Proof}

\begin{Remark}[Auxiliary endpoint norm]\label{rem:endpoint-role}
The scattering bound in Proposition~\ref{ind:half} controls
$Y(I)=L_t^6L_x^\infty(I\times\R)$. Under an energy-space bound $B$,
this implies the scattering condition of Lemma~\ref{lem:strongS}, since
\[
 \|u\|_{S(I)}
 \le \|u\|_{Y(I)}^{6/\widetilde p}
      \|u\|_{L_t^\infty L_x^3(I)}^{1-6/\widetilde p}
 \le C B^{1-6/\widetilde p}\|u\|_{Y(I)}^{6/\widetilde p}.
\]
The source also satisfies
\[
 \int_I\|J\mathcal N(\vec u(t))\|_\X\dd t
 \le C_p B^{p-5}\|u\|_{Y(I)}^6,
\]
because $\|\partial_xf(u)\|_2\le C_pB\|u\|_\infty^p$ and
$\|u\|_\infty\lesssim B$. For finite $Y$ norm, the nonlinear tail
therefore exists as a Bochner integral.
\end{Remark}

\subsection{Variational estimates modulo translations}\label{sec:variational}

The variational estimates rest on the constrained minimization of the
energy. Put $q_1=p+2$ and $q_2=p+1$. Define the associated functionals
\begin{align}\label{eq:Hpositive}
 H_1(\vec u)&:=E(\vec u)-\frac{K_1(\vec u)}{q_1}
       =\frac{p}{2(p+2)}\norm {\vec u}_\X^2,\\
 H_2(\vec u)&:=E(\vec u)-\frac{K_2(\vec u)}{q_2}
       =\frac{p-2}{2(p+1)}\norm{u_x}_2^2
        +\frac{p}{2(p+1)}\bigl(\norm u_2^2+\norm v_2^2\bigr).
        \notag
\end{align}
Both $H_1$ and $H_2$ are positive quadratic forms equivalent to the
squared energy norm.

\begin{lem}\label{lem:scalarminimizer}
For $j=1,2$,
\[
 E_j:=\inf_{\substack{u\in H^1(\R)\setminus\{0\}\\K_j(u,0)=0}}
             E(u,0)=E_Q.
\]
The minimizers are exactly $\pm Q(\,\cdot-a)$, $a\in\R$.
Every minimizing sequence has a subsequence that converges strongly
in $H^1$ after translations and sign changes.
\end{lem}
\begin{Proof}
In the notation of~\cite{IMN2011}, take $d=1$ and $f(z)=|z|^{p+2}/(p+2)$.
Our scalar action and constraints then correspond to $J$, $K_{1,0}$,
and $K_{1,-1}$.
Their Lemma~2.4 and the argument in (2-34)--(2-36) identify $E_j$
with the least stationary energy and show that the minimizers solve
$-u''+u-|u|^pu=0$.
For a constrained minimizer $u$ with $K_2(u,0)=0$, apply the
multiplier argument to the scalar functions $E(a u^\lambda,0)$ and
$K_2(a u^\lambda,0)$, where
$u^\lambda(x)=\lambda u(\lambda x)$. At $(a,\lambda)=(1,1)$, their
$\lambda$-derivatives are $0$ and
$-\tfrac32(p-2)\norm{u_x}_2^2-\tfrac p2\norm u_2^2<0$, respectively.
The first integral and ODE uniqueness identify
the nonzero real $H^1$ solutions as translates of $\pm Q$, so $E_j=E_Q$.

For a minimizing sequence $u_n$, coercivity of $H_j$ and the constraint
give boundedness in $H^1$ and $V_p(u_n)\gtrsim1$. The bound
$V_p(u_n)\le\norm{u_n}_\infty^p\norm{u_n}_2^2$ allows us to translate
and extract a subsequence with a nonzero weak limit $u$ and almost
everywhere convergence. Write $r_n=u_n-u$. Weak convergence and the
Br\'ezis--Lieb lemma~\cite{BL1983} give
\[
 \begin{gathered}
 H_j(u_n,0)=H_j(u,0)+H_j(r_n,0)+o(1),\\
 K_j(u_n,0)=K_j(u,0)+K_j(r_n,0)+o(1).
 \end{gathered}
\]
Amplitude rescaling gives $H_j(w,0)\ge E_Q$ when $w\ne0$ and
$K_j(w,0)\le0$, with equality only if $K_j(w,0)=0$. If $K_j(u,0)>0$,
then $K_j(r_n,0)<0$ for large $n$, so
\[
 E_Q=\lim_{n\to\infty}H_j(u_n,0)\ge H_j(u,0)+E_Q>E_Q.
\]
Hence $K_j(u,0)\le0$. Using $H_j(u,0)\ge E_Q$ in the splitting gives
\[
 H_j(u,0)=E_Q,\qquad \|u_n-u\|_{H^1}^2\lesssim H_j(r_n,0)\longrightarrow0.
\]
Thus $u$ is a minimizer.
\end{Proof}

Testing the stationary equation for $Q$ against $Q$ gives
\[
 S_Q:=\norm Q_{H^1}^2=\norm Q_{p+2}^{p+2},\qquad
 E_Q=\frac{p}{2(p+2)}S_Q.
\]

The first constraint also determines the sharp Sobolev constant.
To see this, rescale the amplitude of $u\ne0$ onto $K_1=0$ and apply
Lemma~\ref{lem:scalarminimizer}:
\[
 S_Q\le
 \left(\frac{\norm u_{H^1}^2}{V_p(u)}\right)^{2/p}
            \norm u_{H^1}^2,
\]
or, equivalently,
\begin{equation}\label{eq:sharpHone}
 \norm u_{p+2}^{p+2}
       \le S_Q^{-p/2}\norm u_{H^1}^{p+2}.
\end{equation}
The nonzero equality cases are precisely the scalar multiples of
translates of $Q$. In particular, for every $\vec u=(u,v)^T\in\X$,
$\norm u_{p+2}^{p+2}\le S_Q^{-p/2}\norm{\vec u}_\X^{p+2}$.

The scalar minimization result extends to $\X$ by removing the
velocity component and rescaling the amplitude to restore the
constraint.

\begin{lem}\label{lem:minimizer}
For $j=1,2$,
\[
 \inf\{E(\vec u):\vec u\in\X\setminus\{0\},\ K_j(\vec u)=0\}=E_Q.
\]
The minimizers are precisely the elements of $\Sc$. For every minimizing
sequence $(\vec u_n)$, there are signs $\varsigma_n\in\{\pm1\}$ and
translations $a_n\in\R$ such that, along a subsequence,
\[
 \|\varsigma_n\T_{-a_n}\vec u_n-\q\|_\X\longrightarrow0.
\]
\end{lem}
\begin{Proof}
If $\vec u=(u,v)^T\ne0$ and $K_j(\vec u)=0$, then
$u\ne0$ and $K_j(u,0)\le0$. Hence there is a unique $s\in(0,1]$ with
$K_j(su,0)=0$. Lemma~\ref{lem:scalarminimizer} yields
\[
 E_Q\le E(su,0)=H_j(su,0)\le H_j(\vec u)=E(\vec u).
\]
Equality forces $s=1$ and $v=0$. The scalar characterization
of the minimizers in that lemma then implies $\vec u\in\Sc$.

For a minimizing sequence $\vec u_n=(u_n,v_n)^T$, let $s_n$ be the
corresponding rescaling factors and write
$c_1=p/[2(p+2)]$, $c_2=p/[2(p+1)]$. The identity
\[
 E(\vec u_n)-E(s_nu_n,0)
  =(1-s_n^2)H_j(u_n,0)+c_j\norm{v_n}_2^2
\]
has two nonnegative terms on the right, both tending to zero. To control
the rescaling factors, write $K_j(\vec u)=A_j(\vec u)-b_jV_p(u)$, where
\[
 \begin{aligned}
 A_1(\vec u)&=\norm {\vec u}_\X^2,& b_1&=1,\\
 A_2(\vec u)&=\tfrac32\norm{u_x}_2^2
          +\tfrac12(\norm u_2^2+\norm v_2^2),&
 b_2&=\frac{p+1}{p+2},
 \end{aligned}
\]
On the nonzero constraint set,
\[
 \tfrac12\norm{\vec u}_\X^2\le A_j(\vec u)
 =b_jV_p(u)\lesssim\norm{\vec u}_\X^{p+2},
 \qquad \norm{\vec u}_\X\gtrsim1.
\]
Since $\norm{v_n}_2\to0$, we deduce from this lower bound and
\eqref{eq:Hpositive} that $H_j(u_n,0)\gtrsim1$ for large $n$. The energy difference above
therefore forces $s_n\to1$. Also $H_j(\vec u_n)=E(\vec u_n)$ bounds
$\norm{u_n}_{H^1}$, so
\[
 \norm{\vec u_n-(s_nu_n,0)^T}_\X
 \le |1-s_n|\norm{u_n}_{H^1}+\norm{v_n}_2\to0.
\]
Applying the scalar minimization lemma to $s_nu_n$ yields the required convergent subsequence.
\end{Proof}

Constrained compactness gives a strict variational gap away from the
standing-wave orbit. Near the orbit, the estimate instead comes from
the Hessian, with the translation direction and the direction detected
by the constraint removed. To identify the latter, let $k_j$ be the
scalar derivative of $K_j(u,0)$ at $Q$. Using the stationary equation, we compute
\begin{equation}\label{eq:kjgradient}
 k_1=-pQ^{p+1},\qquad k_2=-2Q-(p-2)Q^{p+1}.
\end{equation}
Set $h_1=Q$ and $h_2=Q+xQ'$. Then
\begin{equation}\label{eq:negativecomparisons}
 Lh_j=k_j,\qquad
 \pair{Lh_1}{h_1}=-pS_Q<0,\qquad
 \pair{Lh_2}{h_2}=-\frac{p(2p-1)}{p+4}\norm Q_2^2<0.
\end{equation}
Indeed, $L(xQ')=-2Q''$ and
$\norm Q_{p+2}^{p+2}=2(p+2)\norm Q_2^2/(p+4)$; the last pairing follows
by integrating $xQ'Q$ and $xQ'Q^{p+1}$ by parts.

\begin{lem}\label{lem:variationalcoercive}
For $j=1,2$, if $h\in H^1(\R)$ satisfies
$\pair h{Q'}=\pair{k_j}h=0$, then
$\pair{Lh}h\ge c\norm h_{H^1}^2$. More generally, if $\pair h{Q'}=0$, then
\begin{equation}\label{eq:rankonecoercive}
 \pair{Lh}h+C\pair{k_j}h^2\ge c\norm h_{H^1}^2.
\end{equation}
\end{lem}
\begin{Proof}
Let $\chi_0$ be a normalized negative eigenfunction of $L$, with
eigenvalue $-\nu$. In the orthogonal complement of $Q'$, decompose
$h_j=b\chi_0+h_{j,+}$ and $h=a\chi_0+h_+$ along the negative and
positive spectral subspaces. Both $h_j$ are orthogonal to $Q'$.
By \eqref{eq:negativecomparisons}, $b\ne0$ and
\[
 \vartheta_j:=\frac{\pair{Lh_{j,+}}{h_{j,+}}}{\nu b^2}<1.
\]
Under the additional constraint, Cauchy--Schwarz in the positive form gives
\[
 \nu ab=\pair{Lh_{j,+}}{h_+}
 \quad\Longrightarrow\quad
 \nu a^2\le\vartheta_j\pair{Lh_+}{h_+}.
\]
Thus, by the positive spectral gap and the bound on $a$,
\[
 \pair{Lh}h
 =\pair{Lh_+}{h_+}-\nu a^2
 \ge(1-\vartheta_j)\pair{Lh_+}{h_+}
 \gtrsim\norm h_{H^1}^2.
\]

For a general $h\perp Q'$, put
$t=\pair{k_j}h/\pair{Lh_j}{h_j}$ and $h_0=h-th_j$.
Then $h_0\perp Q'$, $\pair{k_j}{h_0}=0$, and
\[
 \pair{Lh}h+C\pair{k_j}h^2
 =\pair{Lh_0}{h_0}
   +t^2\left(\pair{Lh_j}{h_j}+C\pair{Lh_j}{h_j}^2\right).
\]
Choose $C$ so that the parenthesis is positive. The first part of the
lemma controls $h_0$, and $h=h_0+th_j$ completes the proof.
\end{Proof}

The rank-one correction controls the direction excluded by the
linearized constraint. A Taylor expansion turns this into a nonlinear
estimate near the orbit. We use the invariant distance
$d_Q$ constructed in
Section~\ref{sec:modulation}; it is equivalent to $d_0$ throughout
$\X$. In the modulation coordinates
$\varsigma\T_{-y}\vec u=\q+\vec\eta$, with $\vec\eta=(\eta,\zeta)^T$ and
$\pair\eta{Q'}=0$, the expansion reads
\[
 \begin{gathered}
 E(\vec u)-E_Q=\tfrac12\pair{L\eta}\eta
               +\tfrac12\norm\zeta_2^2+O(\norm{\vec\eta}_\X^3),\\
 K_j(\vec u)=\pair{k_j}\eta+O(\norm{\vec\eta}_\X^2).
 \end{gathered}
\]
In particular,
$K_j(\vec u)^2=\pair{k_j}\eta^2+O(\norm{\vec\eta}_\X^3)$.
Substituting these expansions into \eqref{eq:rankonecoercive}, we absorb
the cubic error in a fixed sufficiently small tube and obtain
\begin{equation}\label{eq:localvar}
 E(\vec u)-E_Q+CK_j(\vec u)^2\ge c\,d_Q(\vec u)^2
 \qquad\text{when }d_Q(\vec u)\text{ is sufficiently small}.
\end{equation}

\subsection{Global variational estimates}

To follow solutions after they leave the standing-wave neighborhood,
we need a global version of \eqref{eq:localvar}. Constrained compactness
provides the estimate on bounded sets, while the positive quadratic
forms control large norms. The zero state will be treated separately.

\begin{lem}\label{lem:globalvar}
For every $\nu_0>0$, there are constants $c_{\nu_0},C_{\nu_0}>0$ such
that if $\norm {\vec u}_\X\ge\nu_0$, then for $j=1,2$,
\begin{equation}\label{eq:globalvar}
 E(\vec u)-E_Q+C_{\nu_0}K_j(\vec u)^2\ge c_{\nu_0}d_Q(\vec u)^2.
\end{equation}
\end{lem}
\begin{Proof}
The quadratic forms in \eqref{eq:Hpositive} satisfy
$H_j(\vec u)\ge h_p\norm {\vec u}_\X^2$. Completing the square gives
\[
 E(\vec u)-E_Q+K_j(\vec u)^2
 \ge h_p\norm {\vec u}_\X^2-E_Q-\frac1{4q_j^2}.
\]
Since $d_Q\lesssim d_0\le\norm {\vec u}_\X+\norm\q_\X$, the estimate holds for
large $\norm {\vec u}_\X$. Estimate \eqref{eq:localvar} covers a neighborhood of $\Sc$.

It remains to consider
$\nu_0\le\norm {\vec u}_\X\le M_0$ and $d_Q(\vec u)\ge r_0$, for fixed positive
$M_0,r_0$. We claim that some $\kappa_0,\delta_E>0$ satisfy
\[
 |K_j(\vec u)|\le\kappa_0\quad\Longrightarrow\quad E(\vec u)\ge E_Q+\delta_E
\]
on this region. Otherwise there is a sequence $\vec u_n$ in the region with
$K_j(\vec u_n)\to0$ and $\limsup E(\vec u_n)\le E_Q$. Since
$A_j(\vec u_n)\ge\nu_0^2/2$, we have $b_jV_p(P\vec u_n)\ge\nu_0^2/4$ eventually.
Define
\[
 s_n=\left(\frac{A_j(\vec u_n)}{b_jV_p(P\vec u_n)}\right)^{1/p}.
\]
Then $K_j(s_n\vec u_n)=0$, and the rescaling obeys
\[
 |s_n^p-1|=\frac{|K_j(\vec u_n)|}{b_jV_p(P\vec u_n)}\longrightarrow0,
 \qquad
 \|s_n\vec u_n-\vec u_n\|_\X\le M_0|s_n-1|\longrightarrow0.
\]
Uniform continuity of $E$ on bounded sets and Lemma~\ref{lem:minimizer}
give
\[
 E_Q\le E(s_n\vec u_n)=E(\vec u_n)+o(1)\le E_Q+o(1).
\]
Constrained compactness implies $d_Q(\vec u_n)\to0$, a contradiction.

For $|K_j|\le\kappa_0$, the claim gives the desired bound. For the
remaining states, enlarge $C_{\nu_0}$: the energy has a
uniform lower bound, $d_Q$ has a uniform upper bound, and
$K_j^2\ge\kappa_0^2$. These three regions exhaust the states under consideration.
\end{Proof}

For nonzero states outside the standing-wave neighborhood, the following
proposition gives a common strict sign and quantitative bounds for
$K_1$ and $K_2$ under an energy bound tied to the neighborhood radius.

\begin{pro}\label{prop:sign}
There are constants $c_0,c_1,R_*>0$ such that for every nonzero
$\vec u\in\X$ satisfying
\begin{equation}\label{eq:signhyp}
 E(\vec u)<E_Q+a^2,\qquad d_Q(\vec u)>R,\qquad
 0<a\le c_0R,\qquad 0<R<R_*,
\end{equation}
the values $K_1(\vec u)$ and $K_2(\vec u)$ have the same strict sign.
More precisely,
either
\begin{equation}\label{eq:signbounds}
 \begin{gathered}
 K_j(\vec u)\ge c_1\min\{\norm {\vec u}_\X^2,d_Q(\vec u)\}\quad(j=1,2),
 \\
 \qquad\text{or}\qquad
 K_j(\vec u)\le-c_1d_Q(\vec u)\quad(j=1,2).
 \end{gathered}
\end{equation}
\end{pro}
\begin{Proof}
Fix a sufficiently small $\nu_0>0$. By Sobolev embedding,
$K_j(\vec u)\ge\norm {\vec u}_\X^2/4$ whenever $0<\norm {\vec u}_\X\le\nu_0$.
On $\norm {\vec u}_\X\ge\nu_0$, Lemma~\ref{lem:globalvar} and
\eqref{eq:signhyp} imply
\[
 C_{\nu_0}K_j(\vec u)^2\ge c_{\nu_0}d_Q(\vec u)^2-a^2
                  \ge\tfrac12c_{\nu_0}d_Q(\vec u)^2,
\]
provided $c_0$ is small enough. Thus neither functional vanishes, and
the stated magnitude bounds follow once their signs agree.

Assume that the signs are mixed. Then $u\ne0$, since both functionals
are positive for $(0,v)\ne0$. Let $s>0$ be the unique number with
$K_2(s\vec u)=0$. Along the amplitude path,
\[
 \frac{\mathrm d}{\mathrm d\theta}E(\theta \vec u)
      =\theta^{-1}K_1(\theta \vec u).
\]
The amplitude scalings give
\[
 \begin{array}{ll}
 K_2(\vec u)>0>K_1(\vec u)
  &\Longrightarrow s>1,\quad K_1(\theta\vec u)<0\quad(1\le\theta\le s),\\
 K_2(\vec u)<0<K_1(\vec u)
  &\Longrightarrow s<1,\quad K_1(\theta\vec u)>0\quad(s\le\theta\le1).
 \end{array}
\]
Thus $E$ decreases from $\vec u$ to $W=s\vec u$ in either case, and
\[
 E_Q\le E(W)\le E(\vec u)<E_Q+a^2.
\]
Since nonzero constraint states have a uniform positive norm lower bound,
we can apply Lemma~\ref{lem:globalvar} to $W$ to conclude that
$d_Q(W)\lesssim a$, and hence $d_0(W)\lesssim a$.
The proximity of $W$ to $\Sc$ implies $V_p(PW)/M(W)=1+O(a)$, while
\[
 K_1(\vec u)=s^{-2}\bigl(M(W)-s^{-p}V_p(PW)\bigr).
\]
In the first mixed-sign case $1<s^p<V_p(PW)/M(W)$, and in the second
$V_p(PW)/M(W)<s^p<1$. In both cases $|s-1|\lesssim a$, so
\[
 d_Q(\vec u)\lesssim d_0(\vec u)
 \le d_0(W)+|s^{-1}-1|\norm W_\X\lesssim a.
\]
This contradicts $d_Q(\vec u)>R$ for sufficiently small $c_0$.
The two functionals therefore have a common sign, and the magnitude
estimates above establish \eqref{eq:signbounds}.
\end{Proof}

\section{Scattering of the reference orbit}\label{sec:scattering}

We prove forward scattering of the reference orbit at energy $E_Q$.
The paired profile decomposition and its energy decoupling are given
in~\cite[Proposition~3.3 and Lemma~3.2]{LWZ2026}. The scattering
bounds below control the profiles in the threshold compactness
argument.

\subsection{Scattering below the ground-state energy}

Write $X^1_{\mathrm{eo}}=H^1_{\rm even}(\R)\times L^2_{\rm odd}(\R)$.
The first bound is Proposition~3.4 of~\cite{LWZ2026}. In the threshold
compactness argument, it applies to each member of a reflected pair
escaping to infinity. Each such profile has energy at most $E_Q/2$.

\begin{pro}\label{ind:half}
There is a constant $c_*\in(1/2,1)$, independent of $p>6$, such that
every real datum $\vec u_0\in\X$ with
\[
 E(\vec u_0)<c_*E_Q,\qquad K_1(\vec u_0)>0
\]
generates a global solution scattering in both directions in $\X$.
Moreover,
\[
 \sup_{t\in\R}\norm{\vec u(t)}_\X
 +\norm u_{L_t^6L_x^\infty(\R\times\R)}
 +\norm u_{S(\R)}\le C_p.
\]
\end{pro}

\begin{pro}\label{ind:eo-sc}
If $\vec u_0\in X^1_{\mathrm{eo}}$ satisfies $E(\vec u_0)<E_Q$ and
$K_1(\vec u_0)>0$, its solution is global and scatters in both directions
in $\X$. For every $0<a<E_Q$, these solutions with $E(\vec u_0)\le a$
have a uniform finite $S(\R)$ bound.
\end{pro}

This is Proposition~3.5 of~\cite{LWZ2026}. For the uniform bound with
$E(\vec u_0)\le a$, take any
$a'\in(a,E_Q)$ in the strict energy bound of the cited proposition.
\subsection{Compactness at the exact threshold}

At $E_Q$, the lower bound for $K_2$ may vanish as a solution approaches
a standing wave. The compactness argument still applies. After passing to a subsequence, we distinguish two cases according to whether
$K_1$ tends to zero or stays bounded away from zero.

\begin{lem}\label{ind:small-K1}
If $\vec u_n\in X^1_{\mathrm{eo}}$, $E(\vec u_n)=E_Q$, $K_1(\vec u_n)>0$, and
$K_1(\vec u_n)\to0$, then a subsequence converges strongly in $\X$ to
$\q$ or $-\q$.
\end{lem}
\begin{Proof}
The energy identity gives
\[
 M(\vec u_n)=S_Q-\frac2pK_1(\vec u_n)\to S_Q,\qquad
 V_p(P\vec u_n)=M(\vec u_n)-K_1(\vec u_n)\to S_Q.
\]
Set $s_n=(M(\vec u_n)/V_p(P\vec u_n))^{1/p}\to1$. Then
\[
 K_1(s_n\vec u_n)=0,\qquad
 E(s_n\vec u_n)=H_1(s_n\vec u_n)
 =\frac{p}{2(p+2)}s_n^2 M(\vec u_n)\to E_Q.
\]
Constraint compactness gives $\vec u_n=\varsigma_n\T_{a_n}\q+o_\X(1)$.
By reflection symmetry,
\[
 \norm{\T_{2a_n}Q-Q}_{H^1}
 =\norm{\T_{a_n}Q-\T_{-a_n}Q}_{H^1}\to0.
\]
An unbounded subsequence contradicts weak orthogonality of translations.
Every finite limit $a$ satisfies $\T_{2a}Q=Q$, so $a=0$ by localization.
Fixing the sign on a subsequence proves the claim.
\end{Proof}

\begin{lem}\label{ind:threshold-precompact}
Let $\vec u$ be an even--odd solution defined for all $t\ge0$, with
$E(\vec u)=E_Q$ and $K_1(\vec u)>0$ throughout its forward lifespan.
If it does not scatter as $t\to+\infty$, then $\{\vec u(t):t\ge0\}$
is precompact in $\X$.
\end{lem}
\begin{Proof}
The squared energy norm satisfies $2E_Q\le M(\vec u(t))\le S_Q$, and
$\norm{P\vec u}_{S([0,\infty))}=\infty$. Given $t_n\to\infty$, pass to
a subsequence on which
$K_1(\vec u(t_n))$ converges. A zero limit is covered by
Lemma~\ref{ind:small-K1}. Otherwise, $K_1(\vec u(t_n))\ge\kappa_1>0$
for large $n$. Choose $L_n$ with $\norm{P\vec u}_{S([t_n,t_n+L_n])}\ge n$.
On $I_n=[-t_n,L_n]$, the even--odd solutions
$\vec v_n(t)=\vec u(t_n+t)$ satisfy
\[
 \begin{gathered}
 \sup_{t\in I_n}\norm{\vec v_n(t)}_\X\le S_Q^{1/2},
 \qquad E(\vec v_n)=E_Q,\\
 G(\vec v_n(0))=H_1(\vec v_n(0))
   =E_Q-\frac{K_1(\vec u(t_n))}{p+2}\le E_Q-\frac{\kappa_1}{p+2},\\
 \norm{P\vec v_n}_{S(I_n)}\ge n\longrightarrow\infty.
 \end{gathered}
\]
Here $G$ is the quadratic functional in~\cite[Lemma~B.1]{LWZ2026}.
That lemma depends only on profile decomposition and scattering
below $E_Q$, independently of the one-pass theorem. It yields
\[
 \vec u(t_n)=\UU(-s_n)\Psi+o_\X(1),
 \qquad \Psi\in X^1_{\mathrm{eo}},
\]
along a subsequence. By \eqref{eq:fullhomSdetail}, for any time interval $J$,
\[
 \norm{P\UU(t)\vec u(t_n)}_{S(J)}
 \le \norm{P\UU(t)\Psi}_{S(J-s_n)}+o(1).
\]
If $s_n\to-\infty$, take $J=[0,\infty)$. Then
$\norm{P\UU(t)\Psi}_{S([-s_n,\infty))}\to0$, and
Lemma~\ref{lem:scopen} gives forward scattering. If $s_n\to+\infty$,
take $J=[-t_n,0]$:
\[
 \norm{P\UU(t)\vec u(t_n)}_{S([-t_n,0])}
 \le \norm{P\UU(t)\Psi}_{S((-\infty,-s_n])}+o(1)\longrightarrow0.
\]
With $B=S_Q^{1/2}$, Corollary~\ref{cor:auditfinite} at the right endpoint
$t_n$ gives
\[
 \norm{P\vec u}_{S([0,t_n])}\le2\delta(B,p)\qquad(n\text{ large}),
\]
contradicting the infinite future $S$ norm. Thus $s_n$ is bounded.
If $s_n\to s_*$ along a subsequence, strong continuity gives
$\vec u(t_n)\to\UU(-s_*)\Psi$ in $\X$. Bounded time sequences are covered
by continuity of the flow.
\end{Proof}

\subsection{Relative virial estimate at the standing wave}

For even--odd states, let
\begin{equation}\label{ind:fixed-distance}
 \delta_{\rm eo}(\vec u)=\min_{\varsigma=\pm1}\norm{\vec u-\varsigma\q}_\X.
\end{equation}

Choose a smooth odd function $\phi$ with $\phi(x)=x$ for $|x|\le1$,
$\phi'=0$ for $|x|\ge2$, and $0\le\phi'\le1$, and put
$\phi_R(x)=R\phi(x/R)$,
$I_R(\vec u)=\int\phi_Ruv$.  Integration by parts gives
\begin{align}\label{ind:virialidentity}
 \frac{\dd}{\dd t}I_R(\vec u(t))
 &=-\frac32\int\phi_R'u_x^2
   -\frac12\int(\phi_R'-\phi_R''')u^2
   -\frac12\int\phi_R'v^2
   +\frac{p+1}{p+2}\int\phi_R'|u|^{p+2}\nonumber\\
 &=-K_2(\vec u(t))+\operatorname{Err}_R(\vec u(t)).
\end{align}
In particular, the third-derivative contribution follows from
\[
 -\int\phi_Ru u_{xxx}
  =\int(\phi_R'u+\phi_Ru_x)u_{xx}
  =-\frac32\int\phi_R'u_x^2+\frac12\int\phi_R'''u^2.
\]
For energy solutions, the integrated form of \eqref{ind:virialidentity}
at fixed $R$ follows by smooth approximation on each finite interval,
since both $I_R$ and the right-hand side are continuous on $\X$.

To handle this possible approach to the standing wave, we use the fact
that the truncated virial error vanishes at $\pm\q$. Its variation
near these states is small relative to $K_2$.

\begin{lem}\label{ind:refined-error}
Let $\operatorname{Err}_{R}$ be the error term in the localized virial
identity~\eqref{ind:virialidentity}. For $R\ge1$ and
$\norm{\vec\eta}_\X$ sufficiently small,
\begin{equation}\label{ind:refined-error-bound}
|\operatorname{Err}_{R}(\varsigma\q+\vec\eta)|
\le Ce^{-cR}\norm{\vec\eta}_{\X}+C\norm{\vec\eta}_{\X}^2,
\qquad \varsigma=\pm1,
\end{equation}
where $C,c>0$ are independent of $R$.
Moreover, if $\vec u$ is an even--odd state in a sufficiently small
fixed-center neighborhood of $\{\q,-\q\}$ with $E(\vec u)=E_Q$ and
$K_2(\vec u)>0$, then
\begin{equation}\label{ind:local-K2-distance}
K_2(\vec u)\ge c_0\delta_{\rm eo}(\vec u).
\end{equation}
\end{lem}
\begin{Proof}
The error in \eqref{ind:virialidentity} is
\begin{align*}
 \operatorname{Err}_R(\vec u)
 &=\frac32\int(1-\phi_R')u_x^2
 +\frac12\int(1-\phi_R'+\phi_R''')u^2
 +\frac12\int(1-\phi_R')v^2\\
 &\quad-\frac{p+1}{p+2}\int(1-\phi_R')|u|^{p+2}.
\end{align*}
Since $\pm\q$ are static and $K_2(\pm\q)=0$,
\begin{equation}\label{ind:constant-error-cancel}
 \operatorname{Err}_R(\pm\q)=0.
\end{equation}
For $\vec\eta=(\eta,\zeta)^T$, its linear part is
\[
 3\varsigma\int(1-\phi_R')Q'\eta_x
 +\varsigma\int(1-\phi_R'+\phi_R''')Q\eta
 -(p+1)\varsigma\int(1-\phi_R')Q^{p+1}\eta.
\]
The linear coefficients are supported in $|x|\ge R$ and have $L^2$
norms $O(e^{-cR})$. The quadratic terms have uniformly bounded
coefficients for $R\ge1$. For $\norm{\vec\eta}_\X\le1$, the nonlinear
Taylor remainder is bounded in $L^1$ by
\[
 C_p\int (Q^p|\eta|^2+|\eta|^{p+2})\dd x
 \lesssim(\norm Q_\infty^p+\norm\eta_\infty^p)\norm\eta_2^2
 \lesssim\norm{\vec\eta}_\X^2.
\]
These estimates prove \eqref{ind:refined-error-bound}.

For the local variational bound, apply the rank-one coercivity
\eqref{eq:rankonecoercive} of Lemma~\ref{lem:variationalcoercive} with
$j=2$.  The scalar perturbation is even and hence orthogonal to $Q'$.
The expansions of $E$ and $K_2$, including the positive velocity
quadratic term, yield
\[
 \begin{aligned}
 E(\vec u)-E_Q+CK_2(\vec u)^2
 &\ge c\norm{\vec u-\varsigma\q}_\X^2
          -C'\norm{\vec u-\varsigma\q}_\X^3\\
 &\ge \tfrac12c\norm{\vec u-\varsigma\q}_\X^2
 \end{aligned}
\]
when the neighborhood is sufficiently small. At $E=E_Q$, taking
square roots with $K_2>0$ gives \eqref{ind:local-K2-distance}.
\end{Proof}

\begin{pro}
\label{ind:canonical}
Let $\vec u_*$ be a nonstatic even--odd solution with $E(\vec u_*)=E_Q$.
Suppose that
\[
 \lim_{t\to-\infty}\|\vec u_*(t)-\q\|_\X=0
 \qquad\text{and}\qquad
 K_1(\vec u_*(t))>0\quad\text{for all sufficiently negative }t.
\]
Then $\vec u_*$ exists for all positive times and scatters in $\X$ as $t\to+\infty$.
\end{pro}
\begin{Proof}
A zero of $K_1$ would place $\vec u_*(t)$ on $\Sc$ by
Lemma~\ref{lem:minimizer}, and uniqueness would make $\vec u_*$ static.
Thus $K_1>0$ throughout the lifespan. Since $V_p\ge0$,
\[
 2E_Q\le M(\vec u_*(t))
       =S_Q-\frac2pK_1(\vec u_*(t))\le S_Q.
\]
The continuation criterion implies forward global existence.

To check the sign of $K_2$, fix $\vec u=\vec u_*(t)$ and write
$u=P\vec u$. For $0<s\le1$,
\[
 K_1(s\vec u)=s^2\bigl(K_1(\vec u)+(1-s^p)V_p(u)\bigr)>0,
 \qquad \frac{\dd}{\dd s}E(s\vec u)=s^{-1}K_1(s\vec u).
\]
In particular, for $0<s<1$,
\[
 E_Q-E(s\vec u)=\int_s^1 r^{-1}K_1(r\vec u)\dd r>0.
\]
The constraint $K_2(s\vec u)$ is positive at small $s$. It cannot vanish
on $(0,1)$ by Lemma~\ref{lem:minimizer}, and a zero at $s=1$ would again
place $\vec u$ on $\Sc$. Hence $K_2(\vec u)>0$.

Suppose $\vec u_*$ did not scatter forward.  By
Lemma~\ref{ind:threshold-precompact} and convergence in the past,
\[
 \mathcal K=\overline{\{\vec u_*(t):t\in\R\}}^{\,\X}
\]
is compact. Every state in $\mathcal K$ has energy $E_Q$ and satisfies
$K_2\ge0$. Any state in $\mathcal K$ with $K_2=0$ must be $\q$ or $-\q$.

Choose $\delta>0$ small enough for Lemma~\ref{ind:refined-error} and
for $C\delta\le c_0/4$.  Then take $R$ large enough that
$Ce^{-cR}\le c_0/4$.  For $\vec u_*(t)\in\mathcal K$ with $\delta_{\rm eo}\le\delta$,
the relative estimate and the lower bound for $K_2$ give
\[
 I_R'(t)\le
 \bigl(-c_0+Ce^{-cR}+C\delta\bigr)\delta_{\rm eo}
 \le-\tfrac12c_0\delta_{\rm eo}.
\]
If $\mathcal K\cap\{\delta_{\rm eo}\ge\delta\}$ is nonempty, denote
the minimum of $K_2$ there by $m_\delta>0$. Using the uniform spatial tails
and the $H^1$ bound on $\mathcal K$, we estimate
\[
 \sup_{\vec u\in\mathcal K}|\operatorname{Err}_R(\vec u)|
 \le C_{\mathcal K}\sup_{\vec u\in\mathcal K}
        \int_{|x|\ge R}(u_x^2+u^2+v^2)\dd x
        +C_{\mathcal K}R^{-2}\longrightarrow0.
\]
Here the $H^1$ bound controls the nonlinear tail by the $L^2$ tail.
Take $R$ large enough that the far error is at most $m_\delta/2$.
The near estimate persists, and boundedness of $\delta_{\rm eo}$ on
$\mathcal K$ gives
\begin{equation}\label{ind:strict-global-virial}
 I_R'(t)\le-c_{\mathcal K}\delta_{\rm eo}(\vec u_*(t))<0
                      \qquad(t\in\R).
\end{equation}
Strictness holds because a nonstatic solution cannot reach a standing
wave at a finite time.

Integrating \eqref{ind:strict-global-virial} yields
\[
 c_{\mathcal K}\int_0^t\delta_{\rm eo}(\vec u_*(s))\dd s
 \le I_R(0)-I_R(t)\le 2C_RS_Q\qquad(t\ge0).
\]
Choose $t_n\to\infty$ with $\delta_{\rm eo}(\vec u_*(t_n))\to0$.
Writing $\vec u_*=(u_*,v_*)^T$, we have
\[
 |I_R(t)|\le\norm{\phi_R}_\infty\norm{u_*(t)}_2\norm{v_*(t)}_2
 \le C_RS_Q^{1/2}\delta_{\rm eo}(\vec u_*(t)).
\]
Thus $\lim_{n\to\infty}I_R(t_n)=\lim_{t\to-\infty}I_R(t)=0$. For any
finite $t_0$, strict decrease implies
\[
 0=\lim_{n\to\infty}I_R(t_n)\le I_R(t_0)<0.
\]
This contradiction proves forward scattering.

\end{Proof}

\subsection{Construction and parametrization of the reference orbit}

It remains to construct the positive unstable orbit to which the
preceding proposition applies. Its states at small unstable amplitudes will serve as reference data
for the comparison argument.

\begin{lem}\label{lem:canonical}
Fix a sufficiently small $a_0>0$. There is a unique even--odd solution
$\q+W_+(t)$ on $(-\infty,0]$ such that
\begin{equation}\label{eq:canonicalasym}
 W_+(t)=a_0e^{\mu t}\ep+O_\X(a_0^2e^{2\mu t})
 \qquad(t\le0).
\end{equation}
This solution extends to all $t\in\R$ and scatters forward in $\X$.
As $a_0$ varies over sufficiently small positive values, the resulting
global solutions are time translates of one another.
For each fixed $a_0$, the function
$t\mapsto\lambda_+(W_+(t))$ is positive and strictly increasing
on $(-\infty,0]$. Consequently, for every
$0<b<\lambda_+(W_+(0))$, there exists a unique $\tau_b<0$ such that
\[
 \lambda_+(W_+(\tau_b))=b.
\]
At this time,
\[
 \norm{W_+(\tau_b)-b\ep}_\X\le Cb^2,
\]
where $C$ is independent of $b$.
\end{lem}
\begin{Proof}
Consider the Banach space of continuous functions
$W:(-\infty,0]\to\X$ with norm
\[
 \norm W_\mu:=\sup_{t\le0}e^{-\mu t}\norm{W(t)}_\X,
\]
and define
\begin{equation}\label{eq:LP}
 (\mathscr TW)(t)=a_0e^{\mu t}\ep
 +\int_{-\infty}^t e^{(t-s)J\mathcal L}\NN(W(s))\dd s.
\end{equation}
Set $R_*=2a_0\norm\ep_\X$. For sufficiently small $a_0$,
the estimates \eqref{eq:groupbound}, \eqref{eq:Nquad}, and
\eqref{eq:Nlip} apply on the ball $\norm W_\mu\le R_*$. In particular,
\[
 \begin{aligned}
 \left\|\int_{-\infty}^t
 e^{(t-s)J\mathcal L}\NN(W(s))\dd s\right\|_\X
 \le CR_*^2\int_{-\infty}^t
 e^{\mu(t-s)}e^{2\mu s}\dd s=\frac{CR_*^2}{\mu}e^{2\mu t}.
 \end{aligned}
\]
Thus the integral converges in $\X$, and
\[
 \norm{\mathscr TW}_\mu
 \le a_0\norm\ep_\X+\frac{CR_*^2}{\mu},\qquad
 \norm{\mathscr TW-\mathscr T\widetilde W}_\mu
 \le\frac{CR_*}{\mu}\norm{W-\widetilde W}_\mu.
\]
For small $R_*$, $\mathscr T$ is a contraction of the ball into itself.
Its fixed point satisfies \eqref{eq:canonicalasym} uniformly in $t\le0$,
with constants independent of $a_0$. Since $\ep$ is even--odd and
the map preserves that symmetry, iteration from zero gives an even--odd
fixed point.

Splitting \eqref{eq:LP} at $s$ and using the group law gives, for $s\le t\le0$,
\[
 W_+(t)=e^{(t-s)J\mathcal L}W_+(s)
 +\int_s^t e^{(t-\tau)J\mathcal L}\NN(W_+(\tau))\dd\tau.
\]
Since $J\mathcal L$ differs from the free generator by a bounded operator
on $\X$, this identity is equivalent to the free Duhamel formula.
Therefore $\q+W_+$ is an energy solution, which extends forward
by local well-posedness.
By past convergence and energy conservation,
$E(\q+W_+)=E_Q$. With the orientation
$\kappa=\pair{L\varphi_1}{Q}>0$, the Taylor expansion along the orbit reads
\[
 K_1(\q+W_+(t))
 =\kappa a_0e^{\mu t}+O(a_0^2e^{2\mu t})>0
\]
for all sufficiently negative $t$. The nonzero leading term in
\eqref{eq:canonicalasym} also shows that the solution is nonstatic.
Proposition~\ref{ind:canonical} applies, so $\q+W_+$ is global and
scatters forward in $\X$.

Let $\q+W$ satisfy \eqref{eq:canonicalasym} with coefficient $a_0$.
For fixed sufficiently negative $t$, the eigenmode identity,
\eqref{eq:canonicalasym}, and \eqref{eq:groupbound} give
\[
 \norm{e^{(t-s)J\mathcal L}W(s)-a_0e^{\mu t}\ep}_\X
 \le Ca_0^2e^{\mu(t+s)}\longrightarrow0\quad(s\to-\infty).
\]
By \eqref{eq:groupbound} and \eqref{eq:Nquad}, the Duhamel term satisfies
\[
 \int_{-\infty}^t\norm{e^{(t-\tau)J\mathcal L}\NN(W(\tau))}_\X\dd\tau
 \le Ca_0^2e^{\mu t}\int_{-\infty}^t e^{\mu\tau}\dd\tau<\infty.
\]
Taking $s\to-\infty$ in the mild formula, we deduce that $W=\mathscr TW$
on a sufficiently early half-line.

For sufficiently negative $t_0$, both shifts $W(t_0+\cdot)$ and
$W_+(t_0+\cdot)$ solve \eqref{eq:LP} with coefficient $a=a_0e^{\mu t_0}$.
Their expansions give
\[
 \max\bigl\{\norm{W(t_0+\cdot)}_\mu,\,\norm{W_+(t_0+\cdot)}_\mu\bigr\}
 \le a\norm\ep_\X+Ca^2\le 2a\norm\ep_\X
\]
for sufficiently small $a$. The two shifted functions lie in the
contraction ball and agree for nonpositive times. Hence $W=W_+$ on
$(-\infty,t_0]$, and uniqueness for the Cauchy problem extends the equality
to their common lifespan.

For two sufficiently small coefficients $a_1,a_2>0$, let $W_{a_j}$
denote the perturbation corresponding to $a_j$ and set
$\delta=\mu^{-1}\log(a_2/a_1)$. The time-translated solution has the
expansion
\[
 W_{a_1}(t+\delta)=a_2e^{\mu t}\ep+O_\X(a_2^2e^{2\mu t})
 \qquad(t\to-\infty).
\]
The preceding uniqueness argument identifies the two solutions at
sufficiently negative times. Cauchy uniqueness then yields
\[
 W_{a_2}(t)=W_{a_1}(t+\delta)
 \qquad(t\in\R).
\]

To locate the intersection with each small-amplitude section, set
\[
 r_c(t):=\lambda_+(W_+(t)),\qquad
 R_c(t):=\lambda_+(\NN(W_+(t))).
\]
Using the spectral identity
$\lambda_+(e^{\tau J\mathcal L}z)=e^{\mu\tau}\lambda_+(z)$
in the finite-time mild formula, we obtain
\[
 r_c(t)=e^{\mu(t-s)}r_c(s)
 +\int_s^t e^{\mu(t-\tau)}R_c(\tau)\dd\tau.
\]
The scalar forcing $R_c$ is continuous on $(-\infty,0]$ because $W_+$
is continuous, the nonlinear remainder is locally Lipschitz, and
$\lambda_+$ is bounded. The scalar integral formula then shows that $r_c\in C^1((-\infty,0])$ and
$r_c'=\mu r_c+R_c$ at energy regularity.
For sufficiently small $a_0$, \eqref{eq:canonicalasym} and
$\lambda_+(\ep)=1$ give
\[
 \tfrac12 a_0e^{\mu t}\le r_c(t)\le2a_0e^{\mu t},\qquad
 \norm{W_+(t)}_\X\le Cr_c(t)\qquad(t\le0).
\]
Thus \eqref{eq:Nquad} gives $|R_c(t)|\le C_c r_c(t)^2$. Choosing
$2C_c a_0\le\mu/2$ in the amplitude equation, we obtain
\begin{equation}\label{eq:canonicalamplitude}
 r_c'=\mu r_c+R_c,\qquad |R_c|\le C_c r_c^2,\qquad
 r_c'\ge\frac\mu2r_c>0\qquad(t\le0).
\end{equation}
Hence $r_c$ is strictly increasing on $(-\infty,0]$ and tends
to zero as $t\to-\infty$. For each $0<b<r_c(0)$, continuity
and strict monotonicity provide a unique $\tau_b<0$ with $r_c(\tau_b)=b$.
At this intersection with $\{\vec\eta\in\X:\lambda_+(\vec\eta)=b\}$,
put $A_b=a_0e^{\mu \tau_b}$. The expansion and its unstable projection give
\[
 b=A_b+O(A_b^2),\qquad W_+(\tau_b)=A_b\ep+O_\X(A_b^2).
\]
As $A_b\le a_0$ is small, $A_b\asymp b$ and $|A_b-b|\lesssim b^2$.
Therefore
\[
 \norm{W_+(\tau_b)-b\ep}_\X
 \le |A_b-b|\norm\ep_\X+Cb^2\lesssim b^2
\]
uniformly in $b$.
\end{Proof}

\begin{Remark}
The reference solution $\q+W_+$ constructed in Lemma~\ref{lem:canonical}
scatters forward by Proposition~\ref{ind:canonical}.
In Section~\ref{sec:positive}, we compare nearby data in $\X$ with
a compact arc of this orbit. By compactness and openness of scattering,
all data within a sufficiently small fixed distance of the arc scatter forward.
\end{Remark}

\section{Local dynamics modulo translations}\label{sec:local}

We first choose translation coordinates that separate the hyperbolic
modes from the center component. Energy conservation gives bounds that
remain uniform for as long as the solution stays near the standing-wave
orbit. These bounds allow us to prove orbital trapping
and construct the intermediate section used later to compare positive
exits with the canonical scattering orbit. Throughout this section,
vector norms are taken in $\X$, and constants are independent of the
translation center.

\subsection{Modulation and the energy distance}\label{sec:modulation}

\begin{lem}\label{lem:phase}
There exist constants $0<\delta_{\rm mod}<r_{\rm mod}$ such that every
$\vec u\in\X$ with $d_0(\vec u)<\delta_{\rm mod}$ admits a unique pair
$(\varsigma,y)\in\{\pm1\}\times\R$ satisfying
\[
 \vec\eta:=\varsigma\T_{-y}\vec u-\q=(\eta,\zeta)^T,
 \qquad \norm{\vec\eta}_\X<r_{\rm mod},
 \qquad \pair{\eta}{Q'}=0.
\]
For a solution with $d_0(\vec u(t))<\delta_{\rm mod}$, write
\begin{equation}\label{eq:gauge}
 \vec\eta(t)=(\eta(t),\zeta(t))^T
 =\varsigma\T_{-y(t)}\vec u(t)-\q,
 \qquad \pair{\eta(t)}{Q'}=0.
\end{equation}
The sign $\varsigma\in\{\pm1\}$ is constant on each connected time
interval, and
\begin{equation}\label{eq:yprime}
 \begin{gathered}
 \norm{\vec\eta}_\X\asymp d_0(\vec u),\qquad
 y'=\frac{\pair{\zeta}{Q''}}{D_y},\qquad
 \\
 D_y=\norm{Q'}_2^2-\pair{\eta}{Q''},\qquad
 |y'|+|y''|\le C\norm{\vec\eta}_\X.
 \end{gathered}
\end{equation}
In particular, $y\in C^2$ for energy solutions.
\end{lem}

\begin{Proof}
For fixed $\varsigma$, consider
\[
 \mathfrak h(y,\vec u)=\pair{\varsigma\T_{-y}P\vec u-Q}{Q'}.
\]
Moving the translation onto $Q'$ gives
\[
 \mathfrak h(y,\vec u)=\varsigma\pair{P\vec u}{\T_yQ'},
 \qquad
 \left.\partial_y\mathfrak h(y,\varsigma\T_a\q)\right|_{y=a}=-\pair Q{Q''}=\norm{Q'}_2^2.
\]
Choose an approximate minimizing center $y_0$ with
$\norm{\varsigma\T_{-y_0}\vec u-\q}_\X\le 2d_0(\vec u)$; on $\Sc$
take the exact center. The implicit function theorem gives
$|y-y_0|\lesssim d_0(\vec u)$, so
\[
 d_0(\vec u)\le\norm{\vec\eta}_\X
 \le 2d_0(\vec u)+\norm{\T_{y_0-y}Q-Q}_{H^1}
 \lesssim d_0(\vec u)+|y-y_0|\lesssim d_0(\vec u).
\]

Since $Q$ has no nonzero period and
$\norm{\T_aQ-Q}_{H^1}^2\to2S_Q$ as $|a|\to\infty$, for each $h>0$,
\[
 m(h):=\inf_{|a|\ge h}\norm{\T_aQ-Q}_{H^1}>0.
\]
Choose $h$ small and then take $2r_{\rm mod}<m(h)$. Two admissible
centers $y_1,y_2$ of the same sign satisfy
\[
 \norm{\T_{y_1-y_2}Q-Q}_{H^1}
 \le\norm{\vec\eta_1}_\X+\norm{\vec\eta_2}_\X<2r_{\rm mod}<m(h).
\]
Thus $|y_1-y_2|<h$. Between the two centers,
\[
 \partial_y\mathfrak h(y,\vec u)
 =\norm{Q'}_2^2-\pair{\varsigma\T_{-y}P\vec u-Q}{Q''}
 \ge\tfrac12\norm{Q'}_2^2,
\]
so their zeros coincide. The opposite sign charts are disjoint since
$\norm{Q+\T_aQ}_2^2\ge2\norm Q_2^2$. The phases agree on overlaps.

For time regularity, we have
\[
 \mathfrak h(y,\vec u(t))=\varsigma\pair{u(t)}{\T_yQ'},\qquad
 \partial_t\bigl[\mathfrak h(y,\vec u(t))\bigr]
   =-\varsigma\pair{v(t)}{\T_yQ''}.
\]
Both partial derivatives of $(t,y)\mapsto\mathfrak h(y,\vec u(t))$
are continuous. By the scalar
implicit function theorem, $y\in C^1$.  After using the sign
symmetry, the modulated equations are
\begin{equation}\label{eq:modPDE}
 \eta_t=\zeta_x+y'(Q'+\eta_x),\qquad
 \zeta_t=(L\eta+n(\eta))_x+y'\zeta_x.
\end{equation}
They hold in distributions.  Testing the first equation against $Q'$
recovers the formula for $y'$ in \eqref{eq:yprime}.  With
$N_y=\pair{\zeta}{Q''}$, differentiation against smooth test functions
shows that
\begin{align}
 N_y'&=-\pair{L\eta+n(\eta)}{Q'''}
             -y'\pair{\zeta}{Q'''},\label{eq:Nyprime}\\
 D_y'&=\pair{\zeta}{Q'''}
             +y'\pair{\eta}{Q'''}.\label{eq:Dprime}
\end{align}
The smooth decaying test functions justify these differentiations at
energy regularity, with $\pair{L\eta}{Q'''}=\pair{\eta}{LQ'''}$.
Both $N_y$ and $D_y$ are $C^1$, with $D_y\gtrsim1$.
Thus $y\in C^2$ and
\[
 |y'|+|y''|\lesssim |N_y|+|N_y'|+|N_y||D_y'|
 \lesssim\norm{\vec\eta}_\X.
\]
\end{Proof}

In these coordinates the spectral coefficients are
\begin{equation}\label{eq:lambdas}
 \begin{gathered}
 \lambda_1=\pair{\varphi_2}\zeta,\qquad
 \lambda_2=-\pair{L\varphi_1}\eta,\qquad
 \\
 \lambda_+=\lambda_1+\lambda_2,\qquad
 \lambda_-=\lambda_1-\lambda_2,
 \qquad
 \\
 \vec\gamma=\vec\eta-\lambda_+\ep-\lambda_-\evminus.
 \end{gathered}
\end{equation}
These agree with \eqref{eq:projection} because
$\B(\evminus,\vec\eta)=\lambda_1+\lambda_2$ and
$\B(\ep,\vec\eta)=\lambda_1-\lambda_2$.  Since $\varphi_1$ is even,
$\pair{P\vec\gamma}{Q'}=0$; hence Lemma~\ref{lem:coercive} applies
to $\vec\gamma$.
Using $\varphi_2'=\mu \varphi_1$, $(L\varphi_1)'=\mu \varphi_2$, and $LQ'=0$ in
\eqref{eq:modPDE}, we obtain
\begin{align}
 \lambda_1'&=\mu\lambda_2-\mu\pair{\varphi_1}{n(\eta)}
                     -\mu y'\pair{\varphi_1}\zeta,\label{eq:l1ode}\\
 \lambda_2'&=\mu\lambda_1+\mu y'\pair{\varphi_2}\eta.\label{eq:l2ode}
\end{align}
In terms of the hyperbolic coefficients, these equations read
\begin{equation}\label{eq:abODE}
 \lambda_+'=\mu\lambda_++R_+,\qquad
 \lambda_-'=-\mu\lambda_-+R_-,\qquad
 |R_+|+|R_-|\le C\norm{\vec\eta}_\X^2.
\end{equation}
At energy regularity, we may differentiate \eqref{eq:l2ode} by
transferring spatial derivatives to the smooth eigenfunctions:
\begin{align}\label{eq:l2exact}
 \lambda_2''={}&\mu^2\lambda_2-\mu^2\pair{\varphi_1}{n(\eta)}
       -2\mu^2y'\pair{\varphi_1}\zeta+\mu y''\pair{\varphi_2}\eta\\
 &\quad+\mu(y')^2\pair{\varphi_2}{Q'}
       -\mu^2(y')^2\pair{\varphi_1}\eta
 =\mu^2\lambda_2+O(\norm{\vec\eta}_\X^2).\notag
\end{align}
The term involving $\pair{\varphi_2}{Q'}$ is quadratic.

Set $\rho=E(\vec u(0))-E_Q$.  By conservation of energy and Taylor's
formula,
\begin{equation}\label{eq:energyexpand}
 \rho=\lambda_+\lambda_-+\tfrac12\Hq(\vec\gamma)
                  +R_E(\vec\eta),\qquad
 |R_E(\vec\eta)|\le C\norm{\vec\eta}_\X^3.
\end{equation}
The potential-energy remainder is
\[
 R_E(\vec\eta)=-\frac12\int_0^1(1-s)^2
   \int_\R f''(Q+s\eta)\eta^3\dd x\dd s.
\]
The embedding $H^1\hookrightarrow L^\infty$ bounds this remainder
by $C\norm{\vec\eta}_\X^3$.
The quadratic part follows from
$\Hq(\vec\eta)=2\lambda_+\lambda_-+\Hq(\vec\gamma)$ and
\eqref{eq:normalization}. We can therefore write
\begin{equation}\label{eq:Fdistance}
 \rho+2\lambda_2^2
 =\tfrac12\bigl(\lambda_+^2+\lambda_-^2
                         +\Hq(\vec\gamma)\bigr)+R_E(\vec\eta)
 \asymp\norm{\vec\eta}_\X^2\asymp d_0(\vec u)^2.
\end{equation}
Boundedness of the projections and Lemma~\ref{lem:coercive} show that
the quadratic part controls $\norm{\vec\eta}_\X^2$. In a sufficiently
small chart, the cubic remainder can therefore be absorbed.
Along energy solutions, $\rho+2\lambda_2^2$ is $C^2$. Its square root
defines the local distance, which we extend globally as follows.

Choose $\delta_{\rm loc}>0$ so that every state with
$d_0<2\delta_{\rm loc}$ admits the preceding coordinates.  Let
$\chi\in C^\infty([0,\infty))$ equal $1$ on $[0,1]$ and $0$ on
$[2,\infty)$, with $0\le\chi\le1$.  Define locally
$d_{Q,\rm loc}(\vec u)=\sqrt{E(\vec u)-E_Q+2\lambda_2(\vec u)^2}$ and then set
\begin{equation}\label{eq:distance}
 d_Q(\vec u)=
 \begin{cases}
 \chi(d_0/\delta_{\rm loc})d_{Q,\rm loc}(\vec u)
 +(1-\chi(d_0/\delta_{\rm loc}))d_0(\vec u),
       &d_0(\vec u)<2\delta_{\rm loc},\\
 d_0(\vec u),&d_0(\vec u)\ge2\delta_{\rm loc}.
 \end{cases}
\end{equation}
It is invariant under translations and sign changes,
$d_Q\asymp d_0$, and its zero set is $\Sc$. Where $\chi=1$, we use
$d_Q^2=\rho+2\lambda_2^2$ and the resulting time derivatives.

\subsection{Ejection from the standing-wave neighborhood}

Under the energy condition $\rho\le c_{\rm ej}R^2$, the growth of the
hyperbolic modes gives strict convexity of $d_Q^2$ for
$R\le d_Q\le\delta_*$. This prevents a solution moving outward from
$d_Q=R$ from turning back before it reaches $d_Q=\delta_*$.

\begin{lem}[Two-sided ejection]\label{lem:ejection}
There are $c_{\rm ej}>0$ and $\delta_*>0$ such that the following
holds.  Suppose $0<R<\delta_*$,
$\rho\le c_{\rm ej}R^2$, and $d_Q(\vec u(t_0))=R$.  If, in a direction
$\omega\in\{\pm1\}$,
\[
 \left.\frac{\mathrm d}{\mathrm d\tau}
    d_Q(\vec u(t_0+\omega\tau))^2\right|_{\tau=0}\ge0,
\]
then $d_Q(\vec u(t_0+\omega\tau))$ reaches $\delta_*$ in finite elapsed
time $\tau_*>0$ and increases strictly up to that time. Moreover,
\begin{equation}\label{eq:ejection}
 c_eRe^{\mu\tau}\le d_Q(\vec u(t_0+\omega\tau))
       \le C_eRe^{\mu\tau}\qquad(0\le\tau\le\tau_*).
\end{equation}
The constants are independent of $R$, $t_0$, and the residence time.
At a local minimum with $0<R=d_Q(\vec u(t_0))<\delta_*$ and
$\rho\le c_{\rm ej}R^2$, the conclusion applies in both time directions.
\end{lem}

\begin{Proof}
Shrink $\delta_*$ so that $d_Q\le2\delta_*$ lies entirely in the
region where $d_Q^2=\rho+2\lambda_2^2$.  On $R\le d_Q\le2\delta_*$, the energy assumption and boundedness of
the projections give
\[
 (1-c_{\rm ej})d_Q^2\le d_Q^2-\rho=2\lambda_2^2\lesssim d_Q^2.
\]  By \eqref{eq:l2ode} and
\eqref{eq:l2exact},
\begin{equation}\label{eq:Fconvex}
 \bigl(d_Q^2\bigr)''
 =4(\lambda_2')^2+4\lambda_2\lambda_2''
 =4\mu^2(\lambda_1^2+\lambda_2^2)+O(d_Q^3)
 \ge c\mu^2d_Q^2>0.
\end{equation}
Choose $c_{\rm ej}$ and then $\delta_*$ small, and write
$F(\tau)=d_Q(\vec u(t_0+\omega\tau))^2$. Since $F'(0)\ge0$,
integrating \eqref{eq:Fconvex} while the trajectory remains in the
layer gives
\[
 F'(\tau)\ge c\mu^2R^2\tau,\qquad
 F(\tau)\ge R^2+\tfrac12c\mu^2R^2\tau^2.
\]
Thus $F$ increases and reaches $\delta_*^2$ in finite time by
continuation in the bounded tube.

To retain the exact exponent $\mu$, set
$a(\tau)=\lambda_2(t_0+\omega\tau)$ and
$b(\tau)=\omega\lambda_1(t_0+\omega\tau)$.  Then
\[
 a'=\mu b+O(d_Q^2),\qquad b'=\mu a+O(d_Q^2).
\]
The sign of $a$ is fixed. In the variable $\tau$, $(d_Q^2)'=4aa'\ge0$,
so $\sgn(a)b\ge-Cd_Q^2$. The lower bound $\lvert a\rvert\ge cd_Q$ then gives
\[
 \sgn(a)(a+b)=|a|+\sgn(a)b\ge cd_Q-Cd_Q^2.
\]
After shrinking the tube, $a+b$ has the sign of $a$ and
$h=|a+b|\asymp d_Q$. Its evolution satisfies
\[
 h'=\mu h+O(d_Q^2),\qquad h'\ge\tfrac12\mu h.
\]
Consequently,
\[
 \int_0^\tau d_Q(\vec u(t_0+\omega s))\dd s
 \le C\int_0^\tau h(s)\dd s
 \le C\delta_*.
\]
Integrating $h'/h=\mu+O(d_Q)$ gives \eqref{eq:ejection}:
\[
 \log\frac{h(\tau)}{h(0)}=\mu\tau+O(\delta_*),
 \qquad d_Q(\vec u(t_0+\omega\tau))\asymp Re^{\mu\tau}.
\] At a local minimum
both initial directional derivatives are zero, so the same argument
applies on either side.
\end{Proof}

\subsection{Bounds independent of residence time}\label{sec:trapping}

For initial distance $\eps=d_0(\vec u(0))$ sufficiently small,
\[
 \norm{\vec\eta(0)}_\X\le C\eps,\qquad |\rho|\le C\eps^2.
\]
When $\eps=0$, the solution is stationary, so we assume $\eps>0$
below. We now use the integrable kernel in the stable equation and
\eqref{eq:energyexpand} to control the stable and center components.

\begin{lem}[Uniform stable and center bounds]\label{lem:uniform}
Suppose that $\vec u(t)$ remains in a sufficiently small modulation
tube for $0\le t\le T$. With
\[
 A_*=\sup_{[0,T]}|\lambda_+|,\qquad
 B_*=\sup_{[0,T]}|\lambda_-|,\qquad
 \Gamma=\sup_{[0,T]}\norm{\vec\gamma}_\X,
\]
one has
\begin{equation}\label{eq:uniform}
 B_*\le C(\eps+A_*^2),\qquad
 \Gamma^2\le C(\eps^2+\eps A_*+A_*^3),
\end{equation}
where $C$ is independent of $T$.
\end{lem}

\begin{Proof}
By variation of constants in \eqref{eq:abODE},
\[
 \lambda_-(t)=e^{-\mu t}\lambda_-(0)
       +\int_0^t e^{-\mu(t-s)}R_-(s)\dd s.
\]
Since the integral of its kernel is at most $\mu^{-1}$,
\begin{equation}\label{eq:Bpre}
 B_*\le C\eps+C(A_*^2+B_*^2+\Gamma^2).
\end{equation}
The conserved-energy identity, together with coercivity, also implies
\begin{equation}\label{eq:Gammapre}
 \Gamma^2\le C\eps^2+CA_*B_*
                     +C(A_*^3+B_*^3+\Gamma^3).
\end{equation}
All three quantities are bounded by a constant times the tube radius
$\delta$.  For sufficiently small $\delta$, we can first absorb $B_*^2$
in \eqref{eq:Bpre} and obtain
\[
 B_*\le C(\eps+A_*^2+\Gamma^2).
\]
Absorb $\Gamma^3$ in \eqref{eq:Gammapre}.  The preceding bound and
$B_*\le C\delta$ imply
\[
 B_*^3\le C\delta B_*^2
 \le C\delta(\eps^2+A_*^4+\Gamma^4).
\]
Using $A_*^4\lesssim\delta A_*^3$ and $\Gamma^4\lesssim\delta^2\Gamma^2$
in \eqref{eq:Gammapre}, we obtain
\[
 \Gamma^2\lesssim\eps^2+A_*B_*+A_*^3
 \lesssim\eps^2+\eps A_*+A_*^3+\delta\Gamma^2.
\]
After absorbing the last term, substitute the center bound into the
estimate for $B_*$ to find
\[
 B_*\lesssim\eps+A_*^2+\Gamma^2
 \lesssim\eps+A_*^2+\eps^2+\eps A_*+A_*^3
 \lesssim\eps+A_*^2.
\]
All radius choices are independent of $T$.
\end{Proof}

A solution may remain near the orbit for an arbitrarily long time
before its unstable component grows. The preceding estimates control
the other components throughout this delay. To prove orbital control
on the whole half-line, it therefore suffices to rule out growth of
the unstable coefficient.

Fix a classification radius $R_0>0$ smaller than all the local radii
above, and let
\[
 \tau_{\rm out}:=\inf\{t\in[0,T_+):d_Q(\vec u(t))\ge R_0\},
\]
with $\inf\varnothing=\infty$.  A trajectory staying below this
boundary has a uniform $\X$ bound, so it cannot end at a finite
maximal time.

\begin{pro}[Trapping]\label{prop:trapped}
If a solution with $d_0(\vec u(0))=\eps<\eps_0$ never reaches
$d_Q=R_0$, then it is global forward in time and
\[
 \sup_{t\ge0}d_0(\vec u(t))\le C\eps.
\]
\end{pro}

\begin{Proof}
The tube bound and the continuation criterion imply global
existence.  Choose a fixed $K$ larger than the initial projection
constant.  If $|\lambda_+|$ first reaches $K\eps$, denote the time by
$t_K$, let $\sigma$ be its sign there, and put $r=\sigma\lambda_+$.
At $t_K$ and while $r$ increases thereafter, the first-crossing
property and \eqref{eq:uniform} on $[0,t]$ give
\[
 \sup_{0\le s\le t}|\lambda_+(s)|=r(t)\ge K\eps,\qquad
 \norm{\vec\eta(t)}_\X^2\le C(r^2+\eps^2+\eps r+r^3)\le Cr^2.
\]
For small $R_0$, \eqref{eq:abODE} then gives
\[
 r'=\mu r+O(r^2)\ge\tfrac12\mu r>0.
\]
This inequality holds at $t_K$ and persists at any finite endpoint
of the increasing interval. Thus the interval extends to all
$t\ge t_K$, yielding the contradiction
\[
 K\eps e^{\mu(t-t_K)/2}\le r(t)\lesssim R_0\qquad(t\ge t_K).
\]
By Lemma~\ref{lem:uniform} and \eqref{eq:yprime}, we now have on every
finite interval
\[
 A_*\le K\eps,\quad B_*+\Gamma\lesssim\eps
 \quad\Longrightarrow\quad \sup_{[0,T]}d_0(\vec u(t))\lesssim\eps,
\]
uniformly in $T$.
\end{Proof}

\subsection{Intermediate section and exit sign}

Before the first exit, the magnitude $|\lambda_+|$ of the unstable
coefficient eventually increases strictly. Comparison with the canonical
orbit requires the stable and center components to be smaller than this
magnitude. We
obtain this refinement from the decay in the stable equation and the
conserved energy.

\begin{lem}\label{lem:growingrefinement}
Choose $K$ as in Proposition~\ref{prop:trapped} and then shrink
$\eps_0$.  If
\[
 \begin{gathered}
 t_K=\inf\{0\le t<\tau_{\rm out}:|\lambda_+(t)|=K\eps\}<\infty,
 \\
 \qquad \sigma=\sgn\lambda_+(t_K),\qquad r=\sigma\lambda_+,
 \end{gathered}
\]
then $r$ strictly increases from $t_K$ to a finite first exit, and
\begin{gather}
 \norm{\vec\eta(t)}_\X\le Cr(t),\qquad
 |r'(t)-\mu r(t)|\le Cr(t)^2,
 \qquad r'(t)\ge\tfrac12\mu r(t),\label{eq:growingcoarse}\\
 |\lambda_-(t)|\le C\left(\frac{\eps^2}{r(t)}+r(t)^2\right),
 \qquad
 \norm{\vec\gamma(t)}_\X\le C\bigl(\eps+r(t)^{3/2}\bigr).
 \label{eq:growingpointwise}
\end{gather}
All constants are independent of $t_K$ and the accumulated center
displacement. Every exiting trajectory passes through this growing
section.
\end{lem}

\begin{Proof}
If a trajectory reaches $d_Q=R_0$ without a prior crossing of
$|\lambda_+|=K\eps$, applying Lemma~\ref{lem:uniform} on each
interval $[0,T]$ with $T<\tau_{\rm out}$ gives
\[
 \sup_{0\le t<\tau_{\rm out}}d_Q(\vec u(t))
 \le C_K\eps<R_0
\]
for small $\eps_0$, contradicting continuity at $\tau_{\rm out}$.

The running-maximum argument of Proposition~\ref{prop:trapped}
establishes \eqref{eq:growingcoarse} and preserves strict monotonicity
before the boundary. The solution can be continued while it remains in
the tube. The bound $r'\ge\mu r/2$ then forces a first exit in finite time.

Restart the stable equation at $t_K$. By Lemma~\ref{lem:uniform},
$|\lambda_-(t_K)|\le C\eps$, and hence
\[
 |\lambda_-(t)|\le C\eps e^{-\mu(t-t_K)}
       +C\int_{t_K}^t e^{-\mu(t-s)}r(s)^2\dd s.
\]
The lower growth bound implies
$r(s)\le r(t)e^{-\mu(t-s)/2}$ for $t_K\le s\le t$, whence
\begin{equation}\label{eq:growingstabledecay}
 |\lambda_-(t)|\le C\eps e^{-\mu(t-t_K)}+Cr(t)^2.
\end{equation}
On the other hand,
\[
 \left|\log\frac{r(t)}{K\eps}-\mu(t-t_K)\right|
 \le C\int_{t_K}^t r(s)\dd s\le CR_0.
\]
It follows that
\begin{equation}\label{eq:growingclockdecay}
 e^{-\mu(t-t_K)}=\frac{K\eps}{r(t)}e^{O(R_0)}.
\end{equation}
Substitute \eqref{eq:growingclockdecay} into
\eqref{eq:growingstabledecay}, then use \eqref{eq:energyexpand},
coercivity, and $\norm{\vec\eta}_\X\lesssim r$:
\begin{align*}
 |\lambda_-|\lesssim \eps^2/r+r^2,\qquad
 \norm{\vec\gamma}_\X^2\lesssim\eps^2+r|\lambda_-|+r^3
 \lesssim\eps^2+r^3.
\end{align*}
The constants are independent of the residence time before $t_K$.
\end{Proof}

We choose the intermediate scale so that the center error in
\eqref{eq:growingpointwise} is of the same order as the initial
perturbation. The solution is then close to the unstable eigendirection.
The same estimates determine the signs of the variational functionals
at the first exit.

\begin{lem}[Intermediate section and exit sign]\label{lem:intermediate}
Fix $a_*>0$ sufficiently small relative to $R_0$, and then choose
$\eps_0>0$ sufficiently small so that $\eps_0^{2/3}<a_*/2$.
For $0<\eps<\eps_0$, every trajectory leaving $d_Q<R_0$ first passes
through $|\lambda_+|=b$, where $b=\eps^{2/3}$. Write
\[
 t_b=\inf\{0\le t<\tau_{\rm out}:|\lambda_+(t)|=b\},\qquad
 \sigma=\sgn\lambda_+(t_b).
\]
For any trajectory reaching this section within the tube,
\begin{equation}\label{eq:intermediateerror}
 \vec\eta(t_b)=\sigma b\ep+e_b,\qquad \norm{e_b}_\X\le C\eps.
\end{equation}
The amplitude $r=\sigma\lambda_+$ increases from $b$ to $a_*$
in a finite time $T$, with
\begin{gather}
 r'=\mu r+O(r^2),\qquad r'\ge\tfrac12\mu r,\label{eq:monotone}\\
 \int_0^T r(t_b+s)\dd s\le Ca_*,\qquad
 \mu T=\log(a_*/b)+O(a_*).\label{eq:clock}
\end{gather}
The monotonicity persists to the first exit, at which both
$K_1$ and $K_2$ have sign $\sigma$.
\end{lem}

\begin{Proof}
By the choice of $K$, $|\lambda_+(0)|<K\eps$, and for small $\eps_0$
we have $K\eps<b<a_*/2$. Before the first crossing of $|\lambda_+|=b$
and while $d_Q<R_0$, Lemma~\ref{lem:uniform} gives
\[
 d_Q(\vec u(t))\lesssim\norm{\vec\eta(t)}_\X\lesssim b<R_0.
\]
If an exit occurred without a prior crossing, this bound would hold
at the exit by continuity, contradicting $d_Q=R_0$. Thus
$t_b<\tau_{\rm out}$ for every exiting trajectory. We can now set
$\sigma=\sgn\lambda_+(t_b)$ and $r=\sigma\lambda_+$. The stable and
center components at $t_b$ satisfy
\[
 |\lambda_-|\lesssim\eps^2/b+b^2\lesssim\eps^{4/3},\qquad
 \norm{\vec\gamma}_\X\lesssim\eps+b^{3/2}\lesssim\eps
\]
by Lemma~\ref{lem:growingrefinement}.
In \eqref{eq:intermediateerror}, the remainder is therefore
\[
 e_b=\lambda_-(t_b)\evminus+\vec\gamma(t_b),\qquad
 \norm{e_b}_\X\lesssim\eps.
\]
For $b\le r\le a_*$, \eqref{eq:growingcoarse} gives
\[
 d_Q(\vec u(t))\lesssim r(t)\le a_*\ll R_0,\qquad
 r(t)\ge b e^{\mu(t-t_b)/2}.
\]
By continuation, $r$ reaches $a_*$ in finite time. Integrating
the growth equation, we obtain
\[
 \int_0^s r(t_b+\tau)\dd\tau
 \le\frac2\mu[r(t_b+s)-b],\qquad
 \left|\mu s-\log\frac{r(t_b+s)}b\right|
 \le C\int_0^s r(t_b+\tau)\dd\tau,
\]
which establishes \eqref{eq:clock} together with
$r(t_b+s)\asymp be^{\mu s}$.

With the orientation $\kappa=\pair{L\varphi_1}{Q}>0$ fixed in the
preliminaries, Taylor expansion gives
\begin{equation}\label{eq:Kexp}
 K_1(\q+\vec\eta)=\kappa(\lambda_+-\lambda_-)
                 +O(\norm{\vec\gamma}_\X+\norm{\vec\eta}_\X^2).
\end{equation}
The linear term follows from
\begin{align*}
 K_1'(\q)\vec\eta&=-p\int_\R Q^{p+1}\eta\dd x=\pair{LQ}{\eta},\\
 K_1'(\q)\ep&=\kappa,\qquad K_1'(\q)\evminus=-\kappa.
\end{align*}
During the growing phase,
\[
 \frac{\norm{\vec\gamma}_\X}r\le C\left(\frac\eps r+\sqrt r\right),
 \qquad
 \frac{|\lambda_-|}r\le C\left(\frac{\eps^2}{r^2}+r\right).
\]
At the first exit, $r\asymp R_0$ by
\eqref{eq:growingcoarse} and boundedness of the projections, so
\[
 \frac{|K_1-\sigma\kappa r|}{r}
 \le C\left(\frac\eps{R_0}+\sqrt{R_0}\right)<\frac\kappa2
\]
for small $R_0$ and then small $\eps_0$, so $K_1$ has sign $\sigma$.
To apply Proposition~\ref{prop:sign}, take $R=R_0/2$ and $a=C\eps$.
For $C$ large and $\eps_0$ small, at the first exit
\[
 d_Q(\vec u)=R_0>R,\qquad E(\vec u)<E_Q+a^2,\qquad a\le c_0R.
\]
The proposition gives $\sgn K_2(\vec u)=\sgn K_1(\vec u)=\sigma$.
\end{Proof}

\section{Global dynamics near the standing-wave orbit}\label{sec:global}

It remains to determine what happens after a solution leaves the
standing-wave neighborhood. For a positive exit, we compare the solution
with the scattering orbit constructed in Section~\ref{sec:scattering}.
For a negative exit, we rule out return to the standing-wave neighborhood
and prove finite-time blow-up. Together
with Proposition~\ref{prop:trapped}, these conclusions establish the
classification in Theorem~\ref{thm:classification}.

\subsection{Positive exits and a fixed scattering arc}\label{sec:positive}

We use the first exit time $\tau_{\rm out}$ defined in Section~\ref{sec:trapping}.
Here and below the radii $R_0$ and $\eps_0$ are chosen uniformly for
the initial neighborhood in Theorem~\ref{thm:classification}.
The exit sign is the sign of $K_1$; it is independent of the sign
$\varsigma$ used to choose the standing-wave coordinates.

After fixing $R_0$, choose $a_*>0$ in the range of
Lemma~\ref{lem:intermediate}. Let $r_{\rm nl}$ be the radius of the
fixed ball in \eqref{eq:Nlip}. We require
\[
 2a_*<\lambda_+(W_+(0)),\qquad
 Ca_*<\min\{R_0/2,r_{\rm nl},\tfrac12\log 2\},
\]
where $C$ dominates the uniform constants in the distance, perturbation,
and logarithmic error bounds below.
For $a\in\{a_*/2,2a_*\}$, let $\tau_a$ be the unique time on the local
growing branch of the reference trajectory at which $\lambda_+(W_+(\tau_a))=a$,
as given by Lemma~\ref{lem:canonical}. Set
\begin{equation}\label{eq:arc}
 \mathcal K_+=\{\q+W_+(\tau):
                 \tau_{a_*/2}\le\tau\le\tau_{2a_*}\}.
\end{equation}
The set $\mathcal K_+$ is the continuous image of a compact time interval
on that branch, and every state in $\mathcal K_+$ scatters forward.
By Lemma~\ref{lem:scopen}, there is a number $\rho_*>0$ such that
\begin{equation}\label{eq:arcopen}
 \begin{gathered}
 \dist_{\X}(\vec w,\mathcal K_+)<\rho_*
 \quad\Longrightarrow\quad
 \\
 \vec w\text{ generates a solution that exists for all }t\ge0
 \text{ and scatters forward}.
 \end{gathered}
\end{equation}
Once $a_*$ is chosen, we fix the arc $\mathcal K_+$ and its scattering
radius $\rho_*$. We then choose the initial radius $\eps_0$.

We compare each positive exit with this fixed scattering arc.
The comparison starts at the intermediate section, where the error
is small relative to the unstable amplitude. The growing-phase
estimates then control the amplification of this error.

\begin{pro}[Positive exits]\label{prop:positive}
For sufficiently small $\eps_0>0$, suppose that
$\eps=d_0(\vec u(0))\in(0,\eps_0)$, that $\tau_{\rm out}<T_+$,
and that $K_1(\vec u(\tau_{\rm out}))>0$.  Then $T_+=\infty$ and
$\vec u$ scatters forward strongly in $\X$.
More precisely, there are times $0<t_b<t_a<\tau_{\rm out}$ such that
\[
 \lambda_+(t_b)=b:=\eps^{2/3},\qquad \lambda_+(t_a)=a_*,
\]
and
\begin{equation}\label{eq:trackingfinal}
 \dist_{\X}\bigl(\varsigma\T_{-y(t_b)}\vec u(t_a),\mathcal K_+\bigr)
       \le C a_*\eps^{1/3}.
\end{equation}
The constant is independent of the residence time and of the
translation accumulated before $t_b$.
\end{pro}

\begin{Proof}
By Lemma~\ref{lem:intermediate}, $t_b$ precedes the first exit and
$\sgn\lambda_+(t_b)=\sgn K_1(\vec u(\tau_{\rm out}))=1$. Thus
\begin{equation}\label{eq:positiveintermediate}
 \vec\eta(t_b)=b\ep+e_b,\qquad \norm{e_b}_{\X}\le C\eps.
\end{equation}
By Lemmas~\ref{lem:growingrefinement} and~\ref{lem:intermediate},
$r=\lambda_+>0$ grows from $b$ to $a_*$ with
\begin{equation}\label{eq:positiveclock}
 r'=\mu r+O(r^2),\qquad r'\ge\mu r/2,\qquad
 \norm{\vec\eta}_\X\le Cr.
\end{equation}
The choice of $a_*$ gives $d_Q(\vec u(t))\le Cr(t)\le Ca_*<R_0/2$
up to the $a_*$ crossing. Continuation in the tube and $r'\ge\mu r/2$
therefore ensure $t_a<\tau_{\rm out}$.
Set $T=t_a-t_b$. For $0\le s\le T$, integrating the lower bound
for $r'$ in \eqref{eq:positiveclock} gives
\begin{equation}\label{eq:positiveintclock}
 \int_0^s r(t_b+\tau)\dd\tau
 \le\frac2\mu\bigl[r(t_b+s)-b\bigr].
\end{equation}
Integrating $r'/r=\mu+O(r)$ and applying \eqref{eq:positiveintclock}, we obtain
\begin{equation}\label{eq:positivepartialclock}
 \left|\mu s-\log\frac{r(t_b+s)}b\right|
 \le C\bigl[r(t_b+s)-b\bigr].
\end{equation}
In particular, $\mu T=\log(a_*/b)+O(a_*)$.

Freeze $y_b=y(t_b)$ and set
\[
 \vec u_{\rm fr}(s)=\varsigma\T_{-y_b}\vec u(t_b+s),\qquad
 \vec\eta_{\rm fr}(s)=\vec u_{\rm fr}(s)-\q.
\]
The fixed sign and translation preserve the equation, so
\begin{equation}\label{eq:frozenmild}
 \vec\eta_{\rm fr}(s)=e^{sJ\mathcal L}\vec\eta_{\rm fr}(0)
       +\int_0^s e^{(s-\tau)J\mathcal L}
                  \NN(\vec\eta_{\rm fr}(\tau))\dd\tau.
\end{equation}
At energy regularity, set $B=J\mathcal L-J\mathcal A\in\mathcal L(\X)$.
The free equation for $\vec\eta_{\rm fr}$ has source
$B\vec\eta_{\rm fr}+\NN(\vec\eta_{\rm fr})$. Let $\vec z$ be the difference
between $\vec\eta_{\rm fr}$ and the right-hand side of \eqref{eq:frozenmild}.
We use the identity
\[
 e^{sJ\mathcal L}=e^{sJ\mathcal A}
   +\int_0^s e^{(s-\tau)J\mathcal A}B e^{\tau J\mathcal L}\dd\tau.
\]
Fubini's theorem then gives
\[
 \vec z(s)=\int_0^s\UU(s-\tau)B\vec z(\tau)\dd\tau,
 \qquad
 \norm{\vec z(s)}_\X\le\norm B_{\X\to\X}
                         \int_0^s\norm{\vec z(\tau)}_\X\dd\tau.
\]
Gronwall's inequality gives $\vec z=0$.

Let $\Delta y(s)=y(t_b+s)-y_b$.  The exact relation between moving
and frozen coordinates is
\begin{equation}\label{eq:frozenshift}
 \vec\eta_{\rm fr}(s)
 =\T_{\Delta y(s)}\vec\eta(t_b+s)
       +\T_{\Delta y(s)}\q-\q.
\end{equation}
By \eqref{eq:yprime} and \eqref{eq:positiveintclock},
\[
 |\Delta y(s)|\le C\int_0^s r(t_b+\tau)\dd\tau
                 \le C[r(t_b+s)-b].
\]
Since $\norm{\T_h\vec\eta}_\X=\norm{\vec\eta}_\X$ and
$\norm{\T_h\q-\q}_\X\le C|h|$, we deduce from \eqref{eq:frozenshift} that
\begin{equation}\label{eq:freezecontrol}
 \norm{\vec\eta_{\rm fr}(s)}_{\X}\le Cr(t_b+s),\qquad
 \int_0^T\norm{\vec\eta_{\rm fr}(s)}_{\X}\dd s\le Ca_*.
\end{equation}

Let $\tau_b$ be the local amplitude-$b$ time on the reference branch.
Define the time-shifted reference perturbation and its amplitude by
\[
 \vec\eta_*(s;b)=W_+(\tau_b+s),\qquad
 r_c(s;b)=\lambda_+(\vec\eta_*(s;b)).
\]
At the initial time,
\[
 \vec\eta_*(0;b)=b\ep+O_{\X}(b^2).
\]
Let $T_2$ be the first time at which its amplitude reaches $2a_*$.
The reference amplitude equation \eqref{eq:canonicalamplitude} gives
\[
 \mu T_2=\log(2a_*/b)+O(a_*).
\]
Subtracting the estimate for $\mu T$, we obtain
\begin{equation}\label{eq:independentclocks}
 \mu(T_2-T)=\log2+O(a_*)>0.
\end{equation}
The choice of $a_*$ ensures positivity. Thus $T_2>T$, and the canonical
estimates hold on $[0,T]$. From the two clock estimates,
\begin{gather}
 r(t_b+s)=be^{\mu s+O(a_*)},\qquad
 r_c(s;b)=be^{\mu s+O(a_*)},\notag\\
 \norm{\vec\eta_*(s;b)}_{\X}\le Cr(t_b+s),\qquad
 \int_0^T\norm{\vec\eta_*(s;b)}_{\X}\dd s\le Ca_*.
 \label{eq:referenceclock}
\end{gather}
At $s=T$ we have $r(t_a)=a_*$. By \eqref{eq:referenceclock},
\[
 \left|\log\frac{r_c(T;b)}{a_*}\right|
 \le Ca_*<\tfrac12\log 2.
\]
Thus $r_c(T;b)\in[a_*/\sqrt2,\sqrt2a_*]$ and
$\q+\vec\eta_*(T;b)\in\mathcal K_+$.
Let $e=\vec\eta_{\rm fr}-\vec\eta_*$. The bounds
\eqref{eq:freezecontrol} and~\eqref{eq:referenceclock} place both
perturbations in the ball of \eqref{eq:Nlip} by the choice of $a_*$.
Taking the difference of the two mild equations and applying \eqref{eq:groupbound}
and \eqref{eq:Nlip}, we obtain
\begin{align*}
 \norm{e(s)}_{\X}
 &\le C e^{\mu s}\norm{e(0)}_{\X}\\
 &\quad{}+
 C\int_0^s e^{\mu(s-\tau)}
 \bigl(\norm{\vec\eta_{\rm fr}(\tau)}_{\X}
       +\norm{\vec\eta_*(\tau;b)}_{\X}\bigr)
 \norm{e(\tau)}_{\X}\dd\tau.
\end{align*}
Gronwall's inequality applied to $e^{-\mu s}\norm{e(s)}_\X$, with
\eqref{eq:freezecontrol}--\eqref{eq:referenceclock}, yields
\begin{equation}\label{eq:weightedtracking}
 \norm{e(T)}_{\X}\le C e^{\mu T}e^{Ca_*}\norm{e(0)}_{\X}
 \le C\frac{a_*}{b}(\eps+b^2)
 \le Ca_*\eps^{1/3}.
\end{equation}
The reference endpoint lies in $\mathcal K_+$, so
\eqref{eq:weightedtracking} proves \eqref{eq:trackingfinal}.

Finally choose $\eps_0$ so that $\eps_0^{2/3}<a_*/2$ and
$Ca_*\eps_0^{1/3}<\rho_*$. By
\eqref{eq:trackingfinal} and \eqref{eq:arcopen}, the solution $\vec w$
with $\vec w(0)=\varsigma\T_{-y_b}\vec u(t_a)$ is forward-global and
scatters to a state $\vec w_+$. Symmetry and uniqueness give
$T_+=\infty$ and $\vec u(t_a+s)=\varsigma\T_{y_b}\vec w(s)$ for $s\ge0$.
With $\vec u_+=\varsigma\T_{y_b}\UU(-t_a)\vec w_+$, we have
\[
 \norm{\vec u(t_a+s)-\UU(t_a+s)\vec u_+}_\X
 =\norm{\vec w(s)-\UU(s)\vec w_+}_\X\longrightarrow0
 \qquad(s\to\infty).
\]
\end{Proof}

\subsection{No return after a negative exit}\label{sec:negative}

For a negative exit, local ejection preserves the outward motion until
the solution reaches $d_Q=\delta_*$. By ruling out a first return,
we show that the variational sign remains negative throughout the
remaining forward lifespan. The argument
must allow different translation centers at the two endpoints and
initial data whose spatial primitive is not in $L^2$. We address both
difficulties by introducing a low-frequency cutoff in the virial functional.

Fix the ejection radius $\delta_*$.  We choose $R_0$ sufficiently
small that
\begin{equation}\label{eq:Rchoices}
 R_0^{1/4}\ll\delta_*,\qquad
 \sqrt{R_0}\,[1+\log(\delta_*/R_0)]\ll\delta_*.
\end{equation}
All implicit smallness requirements below involve fixed constants.
The initial radius is then chosen so that the energy condition for ejection
and the energy hypothesis of Proposition~\ref{prop:sign} with radius $R_0/2$
are satisfied. In particular $E_Q/2<E(\vec u(0))<2E_Q$.

\begin{pro}[No return after a negative exit]\label{prop:noreturn}
Let $\vec u$ be a solution with $\eps=d_0(\vec u(0))\in(0,\eps_0)$,
where $\eps_0$ is chosen as above. Suppose that the first exit occurs
at $t_0=\tau_{\rm out}<T_+$ and that $K_1(\vec u(t_0))<0$.
The following bounds hold throughout the remaining forward lifespan.
\begin{equation}\label{eq:negativepersist}
 d_Q(\vec u(t))>R_0\quad(t>t_0),\qquad
 K_j(\vec u(t))\le-cR_0\quad(t\ge t_0),\quad j=1,2.
\end{equation}
\end{pro}

\begin{Proof}
Suppose $t_1>t_0$ is the first return to $d_Q=R_0$. Ejection ensures
an outward interval after $t_0$, and $d_Q\ge R_0$ on $[t_0,t_1]$.
Positive conserved energy keeps the solution nonzero.
By Proposition~\ref{prop:sign} with radius $R_0/2$ and continuity,
\begin{equation}\label{eq:negativeinterval}
 K_1,K_2<0,\qquad -K_1\ge c_Kd_Q,
       \qquad t_0\le t\le t_1.
\end{equation}
At the two endpoints, with independent signs and centers, write
\[
 u(t_i)=\varsigma_i\T_{a_i}Q+\eta_i,\qquad
 \norm{\eta_i}_{H^1}+\norm{v(t_i)}_2\le CR_0,
 \quad i=0,1.
\]

Let $\Pi_\nu$ be the Fourier projection to $|\xi|\le\nu$, where
$0<\nu\le1$. Since $\widehat Q$ is bounded and translations preserve
Fourier absolute values, we have
\begin{gather}
 \norm{\Pi_\nu u(t_0)}_{H^1}\le C(\sqrt\nu+R_0),\qquad
 \norm{\Pi_\nu u(t_0)}_\infty\le C\sqrt\nu,\notag\\
 \norm{\partial_x^{-1}(I-\Pi_\nu)u(t_0)}_2
      \le C(\nu^{-1/2}+R_0/\nu).
 \label{eq:anchorbounds}
\end{gather}
For the primitive bound, estimate the $Q$ term using
$\norm{\widehat Q}_\infty$ and $\int_{|\xi|>\nu}|\xi|^{-2}\dd\xi=2/\nu$,
and the $\eta_0$ term by the multiplier bound $\nu^{-1}$.
Define
\[
 Z_\nu(t)=\partial_x^{-1}(I-\Pi_\nu)u(t_0)
                    +\int_{t_0}^t v(s)\dd s,
 \qquad
 \mathcal T_\nu(t)=\pair{Z_\nu(t)}{v(t)-v(t_1)}.
\]
From $u_t=v_x$,
\[
 \partial_t Z_\nu=v,\qquad \partial_x Z_\nu=u-\Pi_\nu u(t_0),\qquad Z_\nu\in C(H^2).
\]
Using $v_t=\partial_x(u-u_{xx}-f(u))$ and integrating by parts in $x$,
we obtain
\begin{equation}\label{eq:Tridentity}
 \mathcal T_\nu'
   =2\norm v_2^2-K_1-\pair{v(t_1)}v+I_\nu,
 \qquad I_\nu=\pair{\Pi_\nu u(t_0)}{u-u_{xx}-f(u)}.
\end{equation}
Smooth approximation on each finite interval justifies the integrated
identity: the cutoff primitive is bounded on $L^2$, the linear terms
converge in the $H^1$--$H^{-1}$ pairing, and $H^1\hookrightarrow L^\infty$
controls the nonlinear pairing. The continuous integrand gives
$\mathcal T_\nu\in C^1$.

Let $M=M(\vec u(t))$. Since $K_1<0$, the factor
$s=(\norm u_{H^1}^2/V_p(u))^{1/p}$ satisfies $s<1$ and $K_1(su,0)=0$.
Therefore
\[
 E_Q\le \frac{p}{2(p+2)}s^2\norm u_{H^1}^2
 \quad\Longrightarrow\quad M\ge\norm u_{H^1}^2>S_Q.
\]
The linear pairing is bounded by $C(R_0+\sqrt\nu)\sqrt M$ from
\eqref{eq:anchorbounds}, and $\sqrt M\lesssim M$. For the nonlinear
pairing, H\"older's and Young's inequalities show that
\[
 \int|u|^{p+1}\le\norm u_2^{2/p}V_p(u)^{(p-1)/p}
 \le \frac1p\norm u_2^2+\frac{p-1}pV_p(u).
\]
The $L^\infty$ anchor bound then gives
\begin{equation}\label{eq:anchorerror}
 |I_\nu|\le C(R_0+\sqrt\nu)(M+V_p(u)).
\end{equation}
Energy conservation takes the form
\begin{equation}\label{eq:MNidentity}
 M=\frac{2(p+2)}pE-\frac2pK_1,
 \qquad M+V_p(u)=\left(4+\frac8p\right)E
                      -\left(1+\frac4p\right)K_1.
\end{equation}
Since $\norm{v(t)}_2\le d_0(\vec u(t))\le Cd_Q$, we have
\[
 \bigl|\pair{v(t_1)}{v(t)}\bigr|\le CR_0d_Q.
\]
Take $\nu=R_0$. By \eqref{eq:anchorerror}, \eqref{eq:MNidentity}, and
$E<2E_Q$,
\[
 |I_\nu|\le C\sqrt{R_0}(1-K_1).
\]
Inserting these bounds into \eqref{eq:Tridentity} and using the gap in \eqref{eq:negativeinterval}, for small $R_0$, we obtain
\begin{equation}\label{eq:Trlower}
 \mathcal T_\nu'\ge c_{\rm nr}d_Q-C_{\rm nr}\sqrt{R_0}.
\end{equation}
The constants are uniform in the return time, centers, and solution norm.

Set $\delta=\delta_*$. By \eqref{eq:Fconvex}, $d_Q^2$ is strictly convex
wherever $R_0\le d_Q\le2\delta_*$. The endpoint inequalities
$(d_Q^2)'(t_0)\ge0\ge(d_Q^2)'(t_1)$ therefore imply
$\max_{[t_0,t_1]}d_Q>\delta$. Let $T_0,T_1$ be the first and last times
with $d_Q=\delta$.

A time in $[T_0,T_1]$ with $d_Q=\delta$ and $(d_Q^2)'\ne0$ is
isolated. If $(d_Q^2)'=0$ at such a time, continuity keeps $d_Q$
between $R_0$ and $2\delta_*$ in a neighborhood of that time. Strict
convexity there makes the level time isolated in this case as well.
The set of such times is compact and hence finite. For $d_Q>\delta$,
we have $\mathcal T_\nu'\ge0$ by \eqref{eq:Trlower}. Each connected
component of $\{t\in(T_0,T_1):d_Q(\vec u(t))<\delta\}$ has endpoints
at which $d_Q=\delta$.

On the closure $[a,b]$ of such a component, strict convexity ensures a unique minimum
$m=d_Q(t_m)>R_0$. If $m>R_0^{1/4}$, \eqref{eq:Trlower} again shows that
$\mathcal T_\nu'\ge0$. Otherwise,
\[
 \rho\le c_{\rm ej}R_0^2\le c_{\rm ej}m^2,\qquad (d_Q^2)'(t_m)=0.
\]
Lemma~\ref{lem:ejection} applies from $t_m$ in each time
direction.  On either half, of length $\ell$, the resulting bounds are
\[
 c_em e^{\mu\tau}\le d_Q(t_m\pm\tau)
                  \le C_em e^{\mu\tau},\qquad 0\le\tau\le\ell.
\]
At the endpoint $d_Q(t_m\pm\ell)=\delta$, the lower bound gives
$c_em e^{\mu\ell}\le\delta$. Since $m>R_0$, we have
\[
 \ell\le C[1+\log(\delta/R_0)].
\]
Integrating the lower bound and using $\delta\le C_em e^{\mu\ell}$
from the endpoint upper bound, we obtain
\[
 \int_0^\ell d_Q(t_m\pm\tau)\dd\tau
 \ge\frac{c_em}{\mu}(e^{\mu\ell}-1)
 \ge\frac{c_e}{C_e\mu}\delta-\frac{c_e}{\mu}m
 \ge c\delta.
\]
The last inequality uses $m\le R_0^{1/4}$ and \eqref{eq:Rchoices}.
Applying \eqref{eq:Trlower} on both halves and using \eqref{eq:Rchoices}, we find
\[
 \int_a^b\mathcal T_\nu'\dd t
       \ge c\delta-C\sqrt{R_0}[1+\log(\delta/R_0)]>0.
\]
Apply the same estimate forward from $t_0$ and backward from $t_1$,
with starting distance $R_0$. By \eqref{eq:Rchoices},
\[
 \min\left\{\int_{t_0}^{T_0}\mathcal T_\nu'\dd t,\,
              \int_{T_1}^{t_1}\mathcal T_\nu'\dd t\right\}
 \ge c\delta-C\sqrt{R_0}[1+\log(\delta/R_0)]
 \ge c_{\rm end}\delta>0.
\]
The intervening portions have nonnegative increment, so
\begin{equation}\label{eq:Trgain}
 \mathcal T_\nu(t_1)-\mathcal T_\nu(t_0)
                         \ge2c_{\rm end}\delta.
\end{equation}

But $\mathcal T_\nu(t_1)=0$ and \eqref{eq:anchorbounds} give
\[
 \bigl|\mathcal T_\nu(t_1)-\mathcal T_\nu(t_0)\bigr|
 \le CR_0(\nu^{-1/2}+R_0/\nu)
 =C(\sqrt{R_0}+R_0),
\]
contradicting \eqref{eq:Trgain} for small $R_0$. With no return,
continuity and Proposition~\ref{prop:sign} give \eqref{eq:negativepersist}.
\end{Proof}

\subsection{Concavity under a uniform negative gap}\label{sec:concavity}

The no-return proposition gives a uniform negative gap throughout the
remaining lifespan. This allows us to apply the concavity method of
\cite{Levine1974}, using a fixed low-frequency anchor to define an
$L^2$ primitive.

\begin{lem}\label{lem:blowup}
If an energy solution satisfies $K_1(\vec u(t))\le-\sigma<0$
throughout its remaining forward lifespan, then that lifespan is
finite.  At its maximal endpoint $T_+$,
$\norm{\vec u(t)}_{\X}\to\infty$ as $t\uparrow T_+$.
\end{lem}

\begin{Proof}
We take the current time as zero. For fixed $\nu>0$, define
\[
 \begin{gathered}
 Z_\nu(t)=\partial_x^{-1}(I-\Pi_\nu)u(0)+\int_0^t v(s)\dd s,
 \\
 \qquad h(t)=\tfrac12\norm{Z_\nu(t)}_2^2,
 \qquad b(t)=\norm{v(t)}_2^2.
 \end{gathered}
\]
As above, $Z_\nu\in C(H^2)$, $\partial_t Z_\nu=v$, and
$\partial_x Z_\nu=u-\Pi_\nu u(0)$.
Smooth approximation on finite intervals gives
\begin{equation}\label{eq:concavityidentity}
 \begin{gathered}
 h'=\pair{Z_\nu}v,\qquad (h')^2\le2hb,\qquad
 \\
 h''=2b-K_1+I_\nu,
 \quad I_\nu=\pair{\Pi_\nu u(0)}{u-u_{xx}-f(u)}.
 \end{gathered}
\end{equation}
The integrated identity for $h'$ has a continuous integrand, so
$h\in C^2$ without requiring $v_t\in L^2$.

Let $M=M(\vec u(t))$ and $q=(p+1)/(p+2)<1$.  The fixed anchor size
$\epsilon_\nu=\norm{\Pi_\nu u(0)}_{H^1}$ tends to zero as
$\nu\downarrow0$. By H\"older's inequality and Sobolev embedding, we have
$|I_\nu|\le\epsilon_\nu\sqrt M+C\epsilon_\nu V_p(u)^q$,
and the energy identity $V_p(u)=(p+2)(M/2-E)$ implies
\[
 |I_\nu|\le C\epsilon_\nu\bigl[\sqrt M+(M+2|E|)^q\bigr].
\]
Assume $\epsilon_\nu\le1$. Since $q<1$, choose $M_0\ge1$ depending
only on $E,p$ such that for all $M\ge M_0$,
\[
 (p+2)|E|\le pM/8,\qquad
 C[\sqrt M+(M+2|E|)^q]\le pM/8.
\]
For $M\ge M_0$, \eqref{eq:concavityidentity} yields $h''\ge pM_0/4$ and
\[
 h''=2b+\tfrac p2M-(p+2)E+I_\nu
       \ge2b+pM/4\ge(2+p/4)b.
\]
We choose $\nu$ to satisfy
\[
 C\epsilon_\nu[\sqrt{M_0}+(M_0+2|E|)^q]\le\sigma/2.
\]
The large-$M$ bounds persist. For $M\le M_0$, we use the gap $-K_1\ge\sigma$
to infer that
\[
 h''\ge2b+\sigma/2\ge\left(2+\frac{\sigma}{2M_0}\right)b.
\]
Combining the two cases with $(h')^2\le2hb$, we obtain throughout the lifespan
\begin{equation}\label{eq:concavitybounds}
 h''\ge\sigma_0>0,\qquad h''\ge(2+\delta_0)b,
 \qquad hh''\ge(1+\delta_0/2)(h')^2,
\end{equation}
where
$\sigma_0=\min\{pM_0/4,\sigma/2\}$ and
$\delta_0=\min\{p/4,\sigma/(2M_0)\}>0$.

If $T_+=\infty$, then $h''\ge\sigma_0$ gives a time $t_*$ with
$h(t_*),h'(t_*)>0$. On $[t_*,\infty)$, put $g=h^{-\delta_0/2}$. Then
\[
 g'<0,\qquad
 g''=\frac{\delta_0}2h^{-\delta_0/2-2}
     \bigl[(1+\delta_0/2)(h')^2-hh''\bigr]\le0.
\]
The inequality $0<g(t)\le g(t_*)+(t-t_*)g'(t_*)$ contradicts positivity
at a finite time, since
\[
 \norm{Z_\nu(t)}_2\le\nu^{-1}\norm{u(0)}_2
                         +\int_0^t\norm{v(s)}_2\dd s<\infty.
\]
Thus $T_+<\infty$. The continuation criterion in Section~\ref{sec:main}
gives $\norm{\vec u(t)}_\X\to\infty$ as $t\uparrow T_+$.
\end{Proof}

\subsection{Proof of the global classification}\label{sec:completion}

The preceding results show that each solution starting in the initial
neighborhood exhibits at least one of the three behaviors.
It remains to separate scattering from trapping. We do so by computing
the limiting distance of a scattering solution from the standing-wave
orbit.

\begin{lem}
\label{lem:scatterdistance}
If $\vec u$ scatters in $\X$ in either time direction, then in that
 direction
\begin{equation}\label{eq:scatterdistance}
 d_0(\vec u(t))^2\longrightarrow S_Q+2E(\vec u(0)).
\end{equation}
\end{lem}

\begin{Proof}
Consider forward scattering with state $\vec u_+$. For smooth Fourier
data supported away from zero, free oscillatory decay and the uniform
$L^2$ bound give
\[
 \norm{P\UU(t)\vec u_+}_\infty\to0
 \quad\Longrightarrow\quad
 \norm{P\UU(t)\vec u_+}_q\to0\qquad(2<q<\infty).
\]
By density, free unitarity, and $H^1\hookrightarrow L^q$, the same
$L^q$ limit holds on $\X$. Since strong scattering implies
$\norm{u(t)}_{p+2}\to0$, energy conservation shows that
\begin{equation}\label{eq:energyatSC}
 \norm{\vec u(t)}_\X^2
 \longrightarrow 2E(\vec u(0))
 =\norm{\vec u_+}_\X^2.
\end{equation}
Since $Q-Q''=Q^{p+1}$, integration by parts and H\"older's inequality give
\[
 \pair{\vec u(t)}{\T_a\q}_\X=\int_\R u(t,x)Q(x-a)^{p+1}\dd x,
 \]
 and
 \[
 \sup_{a\in\R}|\pair{\vec u(t)}{\T_a\q}_\X|
 \le\norm{u(t)}_{p+2}\norm Q_{p+2}^{p+1}\to0.
\]
Now
\[
 d_0(\vec u(t))^2=\norm{\vec u(t)}_\X^2+S_Q
       -2\sup_{a\in\R}|\pair{\vec u(t)}{\T_a\q}_\X|
 \longrightarrow S_Q+2E(\vec u(0))
\]
by \eqref{eq:energyatSC}. The backward argument is identical.
\end{Proof}

To complete the classification, we choose the radii so that trapping,
comparison with the scattering arc, and the negative-exit argument
all apply to the same initial neighborhood.

\begin{Proof}[Proof of Theorem~\ref{thm:classification}]
We first fix the modulation tube, the coercivity and nonlinear
constants, and $\delta_*$. The radius $R_0$ is chosen for
Propositions~\ref{prop:trapped} and~\ref{prop:noreturn} and the local
estimates. We then take $a_*$, $\mathcal K_+$, and $\rho_*$ as in
Section~\ref{sec:positive}, before choosing $\eps_0$.

We use $C_d^{-1}d_0\le d_Q\le C_dd_0$ and $|\rho|\le C_E\eps^2$.
The initial radius $\eps_0$ must also satisfy
\[
 C_d\eps_0<R_0/2,\qquad
 C_E\eps_0^2<c_{\rm ej}R_0^2,\qquad
 2\sqrt{C_E}\eps_0<c_0R_0/2,
 \qquad C_E\eps_0^2<E_Q/2.
\]
These bounds ensure the energy condition for ejection, the common-sign
condition at $R_0/2$, and $E_Q/2<E(\vec u(0))<2E_Q$.
If $\eps=0$, the solution is stationary by uniqueness.
Assume $0<\eps<\eps_0$.

If the first exit time $\tau_{\rm out}$ defined in
Section~\ref{sec:trapping} is finite, continuity and
$d_Q(\vec u(0))<R_0/2$ imply
\begin{equation}\label{eq:firstexittime}
 0<\tau_{\rm out}<T_+,\qquad d_Q(\vec u(\tau_{\rm out}))=R_0.
\end{equation}
If $\tau_{\rm out}=\infty$, boundedness in the tube permits continuation.
By Proposition~\ref{prop:trapped},
\begin{equation}\label{eq:trappedclassificationbound}
 T_+=\infty,\qquad
 \sup_{t\ge0}d_0(\vec u(t))\le C_T\eps.
\end{equation}

If $\tau_{\rm out}<\infty$, then $(d_Q^2)'(\tau_{\rm out})\ge0$.
Lemma~\ref{lem:ejection} ensures outward growth to $\delta_*$.
With $R=R_0/2$ and $a=2\sqrt{C_E}\eps$, Proposition~\ref{prop:sign}
shows that the signs agree and are strict. By Proposition~\ref{prop:positive}
for positive exits and Proposition~\ref{prop:noreturn} with
Lemma~\ref{lem:blowup} for negative exits,
\[
 \begin{aligned}
 &K_1(\vec u(\tau_{\rm out}))>0
   &&\Longrightarrow T_+=\infty,\quad \vec u\text{ scatters in }\X,\\
 &K_1(\vec u(\tau_{\rm out}))<0
   &&\Longrightarrow T_+<\infty,\quad
      \norm{\vec u(t)}_\X\to\infty\quad(t\uparrow T_+).
 \end{aligned}
\]

Finite-time blow-up excludes both global branches. For a scattering
solution, Lemma~\ref{lem:scatterdistance} gives
\[
 \lim_{t\to\infty}d_0(\vec u(t))^2
 =S_Q+2E(\vec u(0))\ge S_Q+E_Q.
\]
For sufficiently small $\eps_0$, every trapped solution satisfies the
following bounds by \eqref{eq:trappedclassificationbound}.
\[
 \sup_{t\ge0}d_0(\vec u(t))^2\le C_T^2\eps_0^2<\tfrac14(S_Q+E_Q),
 \qquad
 \sup_{t\ge0}d_Q(\vec u(t))\le C_dC_T\eps_0<R_0/2.
\]
Thus the two global branches are disjoint, and the exit characterization
holds in all three cases.

Time reversal $\mathcal R(u,v)^T=(u,-v)^T$ makes
$\widetilde{\vec u}(s)=\mathcal R\vec u(-s)$ a solution. It preserves
$E,K_j,d_0$ and the modulation phase, and sends $(\lambda_1,\lambda_2)$ to
$(-\lambda_1,\lambda_2)$. Hence
\[
 \widetilde\lambda_+=-\lambda_-,\qquad
 \widetilde\lambda_-=-\lambda_+,\qquad
 \widetilde{\vec\gamma}=\mathcal R\vec\gamma,\qquad
 d_Q(\widetilde{\vec u}(s))=d_Q(\vec u(-s)).
\]
Applying the forward result to $\mathcal R\vec u(0)$ gives the backward
classification, with scattering transformed by
$\mathcal R\UU(-s)=\UU(s)\mathcal R$.
\end{Proof}

\begin{Proof}[Proof of Corollary~\ref{cor:topological-partition}]
The partition is disjoint by Theorem~\ref{thm:classification}.
The relative openness of $\mathcal S_+$ follows from Lemma~\ref{lem:scopen}.

For $\vec u_0\in\mathcal B_+$, the first exit time $\tau_{\rm out}$ is
finite. By~\eqref{eq:firstexittime} and the classification above,
$\tau_{\rm out}<T_+$ and $K_j(\vec u(\tau_{\rm out}))<0$ for $j=1,2$.
Continuity and Lemma~\ref{lem:ejection} allow us to choose
$0<t_-<\tau_{\rm out}<t_+<T_+$, with $t_+$ still in the local outward
excursion, such that
\begin{equation}\label{eq:negative-exit-window}
 \max_{0\le t\le t_-}d_Q(\vec u(t))<R_0<d_Q(\vec u(t_+)),
 \qquad
 \max_{t_-\le t\le t_+}K_j(\vec u(t))<0\quad(j=1,2).
\end{equation}
By continuous dependence on the initial data over $[0,t_+]$ and
continuity of $d_Q$ and $K_j$, the strict inequalities in
\eqref{eq:negative-exit-window} persist for nearby data in $\mathcal U_{\eps_0}$.
Writing $\widetilde{\tau}_{\rm out}$ for the first exit time of the
corresponding solution, we have
\[
 \widetilde{\tau}_{\rm out}\in(t_-,t_+),\qquad
 K_1(\widetilde{\vec u}(\widetilde{\tau}_{\rm out}))<0
 \quad\Longrightarrow\quad \widetilde{\vec u}_0\in\mathcal B_+
\]
by Proposition~\ref{prop:noreturn} and Lemma~\ref{lem:blowup} with the same
radii. Thus $\mathcal B_+$ is relatively open and
\[
 \mathcal T_+=\mathcal U_{\eps_0}\setminus(\mathcal S_+\cup\mathcal B_+)
\]
is relatively closed. The homeomorphism $\mathcal R$ gives the backward assertions.

By \cite[Remark~1.1 and Section~5.4]{LWZ2026}, each ordered pair of
behaviors is realized by a nonstationary even--odd solution with
initial state $\vec u_0$ arbitrarily close to $\q$. Since $\Sc$ is
closed and consists of stationary states,
\[
 0<d_0(\vec u_0)\le\norm{\vec u_0-\q}_\X.
\]
The scattering and blow-up alternatives agree in the two theorems.
If the solution is eventually trapped in a given time direction, it is
global in that direction and its first component converges locally to
$\pm Q$~\cite[Theorem~1.1]{LWZ2026}. This local convergence is incompatible
with the $L^{p+2}$ decay of scattering solutions (see the proof of
Lemma~\ref{lem:scatterdistance}). Thus Theorem~\ref{thm:classification}
gives the uniform trapping bound from the initial time.
\end{Proof}

For trapped solutions, the estimate $|y'|\le C\eps$ permits
persistent drift of the center. Theorem~\ref{thm:classification}
does not assert decay of the radiation, convergence of the
modulation speed, or convergence to a traveling wave.
It is a question for future work whether Maul\'en's local asymptotic
stability result~\cite{Maulen2023} extends to general trapped solutions
with a moving center.

\section*{Statements and Declarations}


\subsection*{Competing interests}
The authors declare that they have no financial or non-financial
competing interests relevant to this article.

\subsection*{Data availability}
No datasets were generated or analysed in this theoretical study.

\subsection*{Use of artificial intelligence}
During manuscript preparation, the authors used OpenAI GPT to assist
with revision, organization, and language editing. The authors reviewed
and edited the resulting text and take full responsibility for the
content of the article.

\phantomsection
\addcontentsline{toc}{section}{References}
\providecommand{\bysame}{\leavevmode\hbox to3em{\hrulefill}\thinspace}
\providecommand{\MR}{\relax\ifhmode\unskip\space\fi MR }
\providecommand{\MRhref}[2]{%
  \href{http://www.ams.org/mathscinet-getitem?mr=#1}{#2}
}
\providecommand{\href}[2]{#2}

\end{document}